%% file: main.tex
\documentclass[a4paper,11pt,twoside]{article}
\usepackage[
    top=2.75cm, 
    bottom=2.5cm, 
    inner=2.5cm,
    outer=2.5cm
]{geometry}

\usepackage{times}
\usepackage[british]{babel}

\input{Bernardo/Ber_configs}

    \title{
     \LARGE \textsc{The Coupled Hermitian--Einstein system on products of Sasakian manifolds} 
}
    \author{
     Henrique N. Sá Earp\footnote{\texttt{henrique.saearp@ime.unicamp.br}}
\qandq
    Bernardo S. Vieira\footnote{\texttt{bernardo.vieira@ime.unicamp.br}}
    \\[0.5em]
    Universidade Estadual de Campinas (UNICAMP)
}
\date{}
\hypersetup{pdftitle={The Coupled Hermitian–Einstein system on products of Sasakian manifolds},pdfauthor={Henrique N. Sá Earp and Bernardo S. Vieira},pdflang={en-GB}}

\begin{document}
\emergencystretch 3em 

\numberwithin{equation}{section}

\input{Bernardo/Ber_comandos}

\maketitle

\begin{abstract}
    We construct and classify solutions of the coupled Hermitian--Einstein (CHE) system on products of two Sasakian manifolds, each of dimension at least three. Our Ansatz combines a two-parameter family of Hermitian structures with connections on trivial principal $T^m$-bundles, $m\geq2$. The equations force both factors to be $\eta$-Einstein. For fixed Sasakian structures, Hermitian parameters and coupling constant, we determine all admissible pairs of connection parameters. We then vary the Hermitian parameters and allow independent $\cD$-homotheties of the $\eta$-Einstein factors. For positive coupling, solutions exist if and only if every factor of dimension at least five is null. For negative coupling, they exist if and only if both factors are positive and three-dimensional. In either case, we can choose a non-flat connection with a nonzero central element. For even $m$, the induced structure on the total space has Bismut-parallel torsion. For CHE solutions, it is Bismut--Hermitian--Einstein for negative coupling and satisfies the corresponding pseudo-Hermitian equations for positive coupling.
\end{abstract}

\tableofcontents{}




\clearpage
\phantomsection
\addcontentsline{toc}{section}{Introduction}

\section*{Introduction}

In their study of the infinitesimal moduli space of heterotic $\rG_2$ systems, de la Ossa et al.\ identified a mechanism for constructing instantons from other instantons, thereby motivating the study of coupled $G$-instantons \cite{delaOssa2018a,delaOssa2018,daSilva2026a}. This viewpoint was subsequently developed in the Hermitian setting by García-Fernández and González Molina \cite{Garcia-Fernandez2025}, who studied coupled $\SU(n)$-instantons in connection with the Hull--Strominger system, which Yau viewed as a generalisation of the Calabi problem to the non-Kähler setting \cite{Fu2008,LiYau2005}. More generally, da Silva et al.\ developed a framework for coupled $G$-instantons using generalized geometry, with particular emphasis on the case $G=\rG_2$ \cite{daSilva2026a}. This framework was further explored in the setting of 4-form geometries in \cite{daSilva2026}.

Let $M^{2n}$ be a manifold endowed with a principal $K$-bundle $P$, where the Lie algebra $\fk$ of $K$ is endowed with a nondegenerate, bi-invariant, symmetric bilinear pairing $\pdi{\cdot,\cdot}_\fk$. We say that a pair $((g,J,\omega),\theta)$ consisting of a Hermitian structure $(g,J,\omega)$ on $M$ and a connection 1-form $\theta$ on $P$ with curvature $F_\theta$ of type $(1,1)$ solves the \emph{coupled Hermitian--Einstein (CHE) system} if it satisfies
\begin{align}
    F_\theta\wedge\omega^{n-1} &= \dfrac{z}{n}\tensor\omega^n , \nonumber\\
    \rho_B + \pdi{z, F_\theta}_{\mfrak{k}} &= 0 , \tag{CHE}\label{eq:coupled:Hermitian-einstein:syst:intro}\\
    dd^c\omega -\pdi{F_\theta\wedge F_\theta}_{\mfrak{k}} &= 0 . \nonumber
\end{align}
Here $\rho_B$ is the Bismut--Ricci form of $(g,J,\omega)$, $z$ is a central element in the Lie algebra $\mfrak{k}$, $z\in\fz(\fk)$, and we use the convention $\omega(\cdot,\cdot)\defeq g(\cdot,J\cdot)$. The first equation is the Hermitian--Yang--Mills condition for the connection. The second, which we call the central Bismut--Ricci equation, couples the Bismut--Ricci form of the Hermitian structure to the curvature through the central element $z$, while the third equation is the heterotic Bianchi identity, relating the exterior derivative of the Bismut torsion to a quadratic expression in the curvature. 

The CHE system \eqref{eq:coupled:Hermitian-einstein:syst:intro} was introduced by García-Fernández and González Molina in their study of the Hull--Strominger system and generalized geometry \cite{Garcia-Fernandez2025}, in connection with the coupled $\SU(n)$-instanton equation on holomorphic string algebroids, a class of Courant algebroids introduced in \cite{Garcia-Fernandez2020b}. In particular, a solution of the CHE system induces a generalized Ricci-flat metric on the associated string algebroid for a suitable choice of divergence operator. In terms of the underlying Hermitian structure and connection, the vanishing of the generalized Ricci tensor is expressed by the following system of equations \cite[Proposition~5.6]{Garcia-Fernandez2025}:
\begin{align*}
    \Ric - \frac{1}{4}H^2 + \pdi{i_{e_i}F_\theta, i_{e_i}F_\theta}_\fk + \frac{1}{2}\mcal{L}_{\vtheta_\omega^{\sharp}}g &=0 \\
    d^{*}H - d\vtheta_\omega + \vtheta_\omega^{\sharp}\iprod H &=0 \\
    d^{\theta *}F_\theta + *\pts{F_\theta\wedge *H} + \vtheta_\omega^\sharp\iprod F_\theta &= 0 , 
\end{align*}
where $\Ric$ is the Riemannian Ricci tensor, $\{e_i\}$ denotes an orthonormal frame, $H= d^c\omega$ is the Bismut torsion and $\vtheta_\omega\defeq (d^*\omega)\circ J$ is the Lee form of the Hermitian structure $(g,J,\omega)$. Here $H^2$ is given by $(H^2)_{ij} \defeq H^{\mu\nu}{}_i H_{\mu\nu j}$, where we use the Einstein summation convention. When the Lee form is exact, say $\vtheta_\omega=d\phi$, these equations recover the heterotic supergravity equations of motion for the metric, the 3-form flux and the gauge field \cite[Remark~2.16]{daSilva2026a}. More recently, generalized Ricci flow and pluriclosed flow have provided new approaches to studying the existence and regularity properties of solutions to the Hull--Strominger and coupled Hermitian--Einstein systems \cite{Garcia-Fernandez2026}.

We construct and classify CHE solutions within an Ansatz based on the two-parameter family of Hermitian structures on products of Sasakian manifolds studied by Andrada and Tolcachier \cite{Andrada2024}. Their curvature and torsion formulae allow us to reduce the CHE equations to algebraic conditions on the Sasakian factors and the Gram matrix of the connection parameters.

\paragraph{The Ansatz and the classification result.}

Let $S_i$ be a Sasakian manifold of dimension $2n_i+1$, with $n_i\geq1$, for $i=1,2$, and write
\begin{equation*}
    M^{2n}=S_1\times S_2,
    \qquad n=n_1+n_2+1.
\end{equation*}
We equip $M$ with one of the Hermitian structures $(g_{a,b},J_{a,b},\omega_{a,b})$ of \cite{Andrada2024}, where $a\in\R$ and $b\neq0$. On the trivial principal torus bundle $P=M\times T^m$, we consider connections of the form
\begin{equation*}
    \theta=\theta_0+k\tensor\eta_1+t\tensor\eta_2,
    \qquad k,t\in\R^m,
\end{equation*}
where $\theta_0$ is the pullback of the Maurer--Cartan form of $K=T^m$ to $P$ by the projection $P\to K$, and $\eta_i$ are the contact forms of the factors $S_i$. The Lie algebra $\fk= \Lie(K)\iso \R^m$ is endowed with the pairing $\alpha\langle\cdot,\cdot\rangle_0$, where $\langle\cdot,\cdot\rangle_0$ is the canonical Euclidean inner product and $\alpha$ is a nonzero real constant. The curvature of $\theta$ is of type $(1,1)$ and, by Corollary~\ref{cor:Hermitian-Einstein-instanton:prod:sasakian}, satisfies the Hermitian--Yang--Mills equation.

By Proposition~\ref{prop:central:Bismut-Ricci:eq}, the central Bismut--Ricci equation forces both Sasakian factors to be $\eta$-Einstein. Recall from Definition~\ref{def:eta:einstein} that an $\eta$-Einstein Sasakian metric in dimension $2r+1$ satisfies $\Ric=\lambda g+(2r-\lambda)\eta\otimes\eta$. It is called positive, null or negative according to the sign of $\lambda+2$. This sign is preserved by $\cD$-homothetic deformations, which rescale the transverse metric and the contact form (see \S\ref{parag:D:homothetic:deformations}). When $m\geq2$, Theorem~\ref{theorem:classification:solutions} classifies the pairs $(k,t)$ that yield CHE solutions for fixed Sasakian structures and fixed $a$, $b$ and $\alpha$. If we allow independent $\cD$-homotheties of the factors and vary $a$ and $b$, we obtain the following existence criterion.

\begin{maintheorem}[{Theorem~\ref{theorem:main}}]\label{thm:main:existence}
Let $S_1$ and $S_2$ be $\eta$-Einstein Sasakian manifolds of dimensions at least three. Fix $m\geq2$ and $\alpha\neq0$. After independent $\cD$-homothetic deformations of the factors, the Ansatz above admits a coupled Hermitian--Einstein solution if and only if one of the following holds:
\begin{enumerate}[(i)]
    \item $\alpha>0$, and every factor of dimension at least five is null $\eta$-Einstein;
    \item $\alpha<0$, and both factors are positive $\eta$-Einstein three-manifolds.
\end{enumerate}
Moreover, in either case, the connection can be chosen to be non-flat and the central element to be nonzero.
\end{maintheorem}

Corollary~\ref{cor:classification:CYT} describes the full parameter space of CHE solutions in our Ansatz with vanishing Bismut--Ricci form on the base. Since the Lee form is never closed, no CHE solution in our Ansatz satisfies the Hull--Strominger system (Remark~\ref{rmk:Hull:Strominger}).

\paragraph{The induced geometry on the total space within our Ansatz.}

Our second result concerns the geometry lifted to the total space of the principal bundle. When $m$ is even, we choose an orthogonal left-invariant complex structure on $T^m$. Together with $J_{a,b}$ and the connection $\theta$, this determines a complex structure $\overline J$ on $P$ and a compatible metric
\begin{equation*}
    \overline g=\pi^*g_{a,b}
        -\alpha\langle\theta,\theta\rangle_0.
\end{equation*}
García-Fernández, González Molina and Streets \cite{Garcia-Fernandez2026} relate CHE solutions on the base to Bismut--Hermitian--Einstein (BHE) metrics on the total space of the principal $K$-bundle considered. A Hermitian structure is BHE if its Bismut torsion is closed and its Bismut--Ricci form vanishes. Many known BHE structures have Bismut-parallel torsion \cite{Brienza2026a,Brienza2026}, although examples with non-parallel torsion also exist \cite{Apostolov2026}. For further examples of BHE threefolds, see \cite{Apostolov2026a,Podesta2026,Podesta2026a}. We prove that the lifted torsion is always parallel in our Ansatz.

\begin{maintheorem}[{Corollary~\ref{cor:parallel:torsion:tot:space}}]\label{thm:main:torsion}
Let $((g_{a,b},J_{a,b},\omega_{a,b}),\theta)$ be a coupled Hermitian--Einstein solution in the preceding Ansatz, with $m$ even. The induced pseudo-Hermitian structure $(\overline g,\overline J,\overline\omega)$ on $P$ satisfies
\begin{equation*}
    \overline\rho_B=0,
    \qquad d\overline H_B=0,
    \qquad \overline\nabla^B\overline H_B=0.
\end{equation*}
For $\alpha<0$, the metric is positive definite, and the induced structure is therefore Bismut--Hermitian--Einstein. For $\alpha>0$, its signature is $(2n,m)$, where $2n=\dim M$.
\end{maintheorem}

In fact, parallelism of the lifted torsion holds for every connection in the Ansatz, independently of the CHE equations. We prove it in \S\ref{subsec:bismut:parallel} by describing the lifted Bismut connection and identifying the parallel forms from which the torsion is built. For CHE solutions, closedness of the torsion and the vanishing of the Bismut--Ricci form follow from the total-space construction in \cite[Proposition~5.10]{Garcia-Fernandez2026}. This separates the role of the product geometry from that of the coupled equations.

In \S\ref{subsec:Explicit:examples}, we give explicit CHE solutions on compact products whose factors are spheres, Heisenberg manifolds, compact quotients of $\widetilde{\SL}(2,\R)$ or links of isolated singularities. In Example~\ref{ex:CHE:quasiregular}, the second factor can be chosen to carry a quasi-regular Sasakian structure that is not regular. We also record the relation between suitable $\SU(4)$-structures and the heterotic $\Spin(7)$ system in Remark~\ref{rmk:SU4:heterotic:Spin7}. A detailed treatment of that case is left for further work.

The paper is organised as follows. Section~\ref{sec:preliminaries} fixes our conventions and recalls the Hermitian and Sasakian geometry used in the construction. Section~\ref{sec:construction} contains the classification, the proof that the torsion on the total space is parallel, and the examples. Appendix~\ref{sec:sign:conventions} compares the sign conventions for the coupled system. Appendix~\ref{sec:torus:bundle:appendix} recalls related torus-bundle constructions from \cite[\S~6.3.2]{GonzalezMolina2024} and compares them with our Ansatz.

\paragraph{Conventions and notation.}
Following Andrada and Tolcachier \cite[eq.~5.2]{Andrada2024}, we take the fundamental 2-form of a $\U(n)$-structure $(g,J,\omega)$ to be
\begin{equation*}
    \omega(X,Y)\defeq g(X,JY).
\end{equation*}
For the curvature of a connection $\nabla$ on a vector bundle $E\to M$ we use the convention
\begin{equation*}
    R_\nabla(X,Y)=[\nabla_X,\nabla_Y]-\nabla_{[X,Y]}, \quad X,Y\in\fX(M).
\end{equation*}
Moreover, the \emph{Ricci tensor} for a connection $\nabla$ on $TM$ is defined by
\begin{equation*}
    \Ric_\nabla(X,Y)\defeq\tr\pts{Z\mapsto R_\nabla(Z,X)Y}, \quad X,Y\in\fX(M).
\end{equation*}

\paragraph*{Acknowledgements.}
We thank Mario García-Fernández for pointing out the relation between our construction and that of Raúl González Molina, and for suggesting the study of the Bismut--Hermitian--Einstein condition and the parallelism of the Bismut torsion on the total space. We are grateful to Beatrice Brienza for her help in completing the computation establishing the parallelism of the lifted Bismut torsion. We also thank Raúl González Molina for reading the manuscript and helping us clarify the relationship between the two constructions, as well as for his suggestions concerning quasi-regular examples, the Hull--Strominger system, the moduli problem for CHE solutions within our Ansatz and the relevant literature.

\noindent\textbf{HSE} is supported by FAPESP grants 2020/09838-0, with BI0S--Brazilian Institute of Data Science;
2021/04065-6, with BRIDGES--Brazil--France Interplays in Gauge Theory, Extremal Structures and Stability;
2024/00923-6, with CBG--Brazilian Centre for Geometry; and by the Brazilian National Council for Scientific and Technological Development (CNPq), through the PQ-A Productivity Grant 307145/2025-5.

\noindent\textbf{BV} is supported by FAPESP grant 2024/09514-1.

\paragraph*{Declaration of AI use.}
The authors used ChatGPT and Codex (OpenAI) as assistive tools during the preparation of this manuscript, primarily for computations, proofreading and English-language editing. These tools also assisted with exploratory mathematical discussions, literature searches, the drafting and revision of parts of the text and proofs, and \LaTeX{} and bibliography formatting. The principal research ideas and main results originated with the authors. All mathematical arguments were either developed by the authors or independently verified by them. The authors critically reviewed all AI-assisted material and take full responsibility for the accuracy, originality and integrity of the manuscript.

\newpage
\section{Preliminaries on geometric structures}\label{sec:preliminaries}

This section fixes the geometric conventions used throughout the paper and recalls the structures underlying our Ansatz. We begin with the tensorial description of $G$-structures, then review the Hermitian and Sasakian geometry needed for the CHE equations. We conclude with the two-parameter family of Hermitian structures on products of Sasakian manifolds that provides the geometric setting for our construction.

\subsection{\texorpdfstring{$G$}{G}-structures}

We present the tensorial description of $G$-structures following the conventions of \cite{Fadel2024}; see also \cite{Loubeau2023, Dwivedi2024}. A $G$-structure on a manifold $M^n$ is a reduction of the frame bundle
\[
    \GL(n,\R) \ \cdots \ P_{\GL}(M)\longrightarrow M
\]
to a principal $G$-subbundle $P_G\to M$. 

In many important cases, such a reduction is equivalent to the existence of a finite collection of tensor fields pointwise modelled on a fixed collection of tensors on $\R^n$. More precisely, this happens when $G$ is the stabiliser of some model tensors under the natural right action of $\GL(n,\R)$ defined by
\begin{align*}
    (v,A)\longmapsto A^{-1}v,
    \qforq
    v\in \R^n \qandq
    (\alpha,A)\longmapsto A^*\alpha=\alpha\circ A,
    \qforq
    \alpha\in(\R^n)^*.
\end{align*}
Let $\{e_i\}\subset \R^n$ be the standard basis and let $\{e^i\}\subset (\R^n)^*$ be its dual basis. Write a $(p,q)$-tensor $\xi_{\circ}\in \cT^{p,q}(\R^n)$ as
    \[
    \xi_{\circ}
    =
    \xi^{i_1\ldots i_p}{}_{j_1\ldots j_q}\ 
    e_{i_1}\otimes\cdots\otimes e_{i_p}
    \otimes
    e^{j_1}\otimes\cdots\otimes e^{j_q},
\]
where $
    \xi^{i_1\ldots i_p}{}_{j_1\ldots j_q}
    \defeq
    \xi_{\circ}
    (e^{i_1},\ldots,e^{i_p},e_{j_1},\ldots,e_{j_q})
    \in \R$, 
and the Einstein summation convention is used throughout. The induced right action of $A\in\GL(n,\R)$ on $\xi_{\circ}$, corresponding to arbitrary changes of frame, is given by
\begin{align*}
    \xi_{\circ}\cdot A
    \defeq
    \xi^{i_1\ldots i_p}{}_{j_1\ldots j_q}
    A^{-1}e_{i_1}\otimes\cdots\otimes A^{-1}e_{i_p}
    \otimes
    A^*e^{j_1}\otimes\cdots\otimes A^*e^{j_q}.
\end{align*}
We denote the stabiliser of $\xi_{\circ}$ under this right $\GL(n,\R)$-action by
\[
    \Stab(\xi_{\circ})
    \defeq
    \{A\in\GL(n,\R):\xi_{\circ}\cdot A=\xi_{\circ}\}.
\]
More generally, if $\xi_{\circ}=\pts{(\xi_{\circ})_1,\ldots,(\xi_{\circ})_k}$ is a finite collection of tensors, then $\GL(n,\R)$ acts componentwise, so that
\[
    \Stab(\xi_{\circ})
    =
    \bigcap_{i=1}^k \Stab\big((\xi_{\circ})_i\big).
\]

\subsection{\texorpdfstring{$\U(n)$}{U(n)}-structures}\label{subsec:U(n):structures}

A \emph{$\U(n)$-structure} on $M^{2n}$ is a pair $(g,\omega)$, where $g$ is a Riemannian metric on $M$ and $\omega\in \Omega^2(M)$ is the fundamental 2-form pointwise modelled on 
    \begin{equation*}
    \omega_0 = e^{12} + e^{34}+ \cdots +e^{2n-1}\wedge e^{2n}\in \Lambda^2(\R^{2n})^* , 
\end{equation*}
where $\{e^1,\ldots,e^{2n}\}$ is the standard dual basis of $(\R^{2n})^*$. At each point of $M$, we take the model in a $g$-orthonormal coframe. Alternatively, a $\U(n)$-structure is a pair $(g,J)$, where $J$ is a $g$-orthogonal almost complex structure, that is, 
\begin{equation*}
    J^2=-\id \qandq g(J\cdot,J\cdot)= g(\cdot, \cdot).
\end{equation*}
The equivalence between the two definitions is given by
\begin{equation*}
    \omega(\cdot,\cdot)=g(\cdot,J\cdot).
\end{equation*}
The volume form $\vol_M=\frac{1}{n!}\omega^n$ determines the orientation we use on $M$. We denote by $\Lambda_\omega$ the contraction on 2-forms characterised by
\begin{equation*}
    \beta\wedge\omega^{n-1}=\frac{1}{n}(\Lambda_\omega\beta)\,\omega^n.
\end{equation*}
From now on, we shall refer to a $\U(n)$-structure as the triple $(g,J,\omega)$.

Following \cite{Matsuo2009}, we define the action of $J$ on any $p$-form $\alpha$ on $M$ as follows:
\begin{equation*}
    \begin{aligned}
        J\alpha &\defeq \alpha \\
        (J\alpha)(X_1, \cdots, X_p) &\defeq (-1)^p\alpha(JX_1,\cdots, JX_p)
    \end{aligned}
    \qquad
    \begin{aligned}
        &\textrm{for } p=0\\
        &\textrm{for } p>0 ,
    \end{aligned}
\end{equation*}
where $X_1, \cdots, X_p$ are vector fields on $M$. In particular, $J\omega=\omega$. Using this action, we define the real differential operator $d^c$ on any $p$-form $\alpha\in \Omega^p(M)$ by
\begin{equation*}
    d^c\alpha\defeq -J^{-1}dJ\alpha = (-1)^pJdJ\alpha .
\end{equation*}
For integrable $J$ this gives $d^c=i(\bar\partial-\partial)$ and $dd^c=2i\partial\bar\partial$, with the torsion sign used in \cite[eqs.~5.6 and~6.3]{Andrada2024}.

The \emph{Lee form} of a $\U(n)$-structure $(g,J,\omega)$ on $M^{2n}$ is defined by
\begin{equation*}
    \vtheta_\omega 
    \defeq -Jd^*\omega
    = d^*\omega(J\cdot) ,
    \qquad
    d\omega^{n-1}=\vtheta_\omega\wedge\omega^{n-1}.
\end{equation*}
Here $d^*$ is the metric codifferential.

A $\U(n)$-structure $(g,J,\omega)$ is called \emph{Hermitian} if $J$ is integrable. Equivalently, its \emph{Nijenhuis tensor} vanishes:
\begin{equation*}
    N_J(X,Y)
    \defeq [JX,JY] - J[X,JY] - J[JX,Y]- [X,Y] \equiv 0
     , \quad \forall X, Y\in \fX(M) .
\end{equation*}

Every Hermitian manifold $(M,g,J)$ admits a unique compatible metric connection $\nabla^B$ with totally skew-symmetric torsion $H_B$, called the \emph{Bismut connection} \cite[Theorem~10.1]{Friedrich2002b}. It is given by
\begin{equation*}
    \nabla^B=\nabla^g + \frac{1}{2}g^{-1}H_B, \quad 
    H_B(X,Y,Z) = d^c\omega(X,Y,Z) = -d\omega(JX,JY,JZ),
\end{equation*}
where $\nabla^g$ denotes the Levi-Civita connection of $g$.

The \emph{Bismut--Ricci form} $\rho_B$ of the Bismut connection $\nabla^B$ is given explicitly, with respect to a $g$-orthonormal basis $\{e_1,\cdots, e_{2n}\}$ of $TM$ at a point, by
\begin{equation*}
    \rho_B(V,W)
    = \dfrac{1}{2}\sum_{j=1}^{2n} g\pts{R_{\nabla^B}(V,W)e_j,Je_j}.
\end{equation*}

We shall use the following classes of Hermitian structures.

\begin{definition}
    A Hermitian structure $(g,J,\omega)$ on $M^{2n}$ is called
    \begin{enumerate}[(1)]
        \item \emph{strong Kähler with torsion (SKT)} or \emph{pluriclosed} when the Bismut torsion 3-form is closed, $dd^c\omega=0$.

        \item \emph{Calabi--Yau with torsion (CYT)} when $\rho_B\equiv 0$.

        \item \emph{Bismut--Hermitian--Einstein (BHE)} when it is SKT and CYT.
    \end{enumerate}
\end{definition}

\begin{remark}
    The CYT condition for a Hermitian manifold $(M^{2n},g,J,\omega)$ is equivalent to the reduction of the restricted holonomy $\Hol^0(\nabla^B)$ of the Bismut connection $\nabla^B$ to $\SU(n)$, $\Hol^0(\nabla^B)\subset \SU(n)$.
\end{remark}

\subsection{The Coupled Hermitian--Einstein system and generalized Ricci-flatness}

Let $M^{2n}$ be a manifold endowed with a principal $K$-bundle $P$, where the Lie algebra $\fk$ of $K$ is endowed with a nondegenerate, bi-invariant, symmetric bilinear pairing $\pdi{\cdot,\cdot}_\fk$. 

\begin{definition}\label{def:CHE:system}
    We say that a pair $((g,J,\omega),\theta)$ consisting of a Hermitian structure $(g,J,\omega)$ on $M$ and a connection 1-form $\theta$ on $P$ with curvature $F_\theta$ of type $(1,1)$ is a solution of the \emph{coupled Hermitian--Einstein (CHE) system} if it satisfies
    \begin{align}\label{eq:coupled:Hermitian-einstein:syst}
        F_\theta\wedge\omega^{n-1} &= \dfrac{z}{n}\tensor\omega^n , \nonumber\\
        \rho_B + \pdi{z, F_\theta}_{\mfrak{k}} &= 0 , \\
        dd^c\omega -\pdi{F_\theta\wedge F_\theta}_{\mfrak{k}} &= 0 , \nonumber
    \end{align}
    where $\rho_B$ is the Bismut--Ricci form of $(g,J,\omega)$, and $z$ is a central element in the Lie algebra $\mfrak{k}$, $z\in\fz(\fk)$.
\end{definition}

\begin{remark}[Original formulation]\label{rmk:CHE:original}
    The coupled Hermitian--Einstein system was formulated in \cite[Definition~5.1]{Garcia-Fernandez2025} on a complex manifold $(M,J)$ of complex dimension $n$, endowed with a holomorphic principal $G$-bundle $P$. Here $G$ is a complex reductive Lie group whose Lie algebra $\fg$ carries a nondegenerate, bi-invariant, symmetric bilinear pairing $\pdi{\cdot,\cdot}$ such that $\pdi{\fk,\fk}\subset\R$ for every compact Lie subalgebra $\fk\subset\fg$. In this formulation, the unknowns are a Hermitian metric $g$ on $(M,J)$ and a reduction $h$ of $P$ to a maximal compact subgroup $K\subset G$.

    The reduction $h$ determines a Chern connection on the associated principal $K$-bundle $P_h$, with curvature $F_h$ of type $(1,1)$. The pair $(g,h)$ is a solution if it satisfies \eqref{eq:coupled:Hermitian-einstein:syst} with $F_h$ in place of $F_\theta$.

    Conversely, by the Chern correspondence for principal bundles \cite[Proposition~3.1.5]{Sandon2005}, a connection $\theta$ on a smooth principal $K$-bundle $Q$ with $F_\theta=F_\theta^{1,1}$ defines a holomorphic structure on its complexification $P\defeq Q\times_{K}G$. Thus, for such $G$ and $K$, a solution in the sense of Definition~\ref{def:CHE:system} determines a solution of the original system on $(M,J)$ and the resulting holomorphic bundle $P$.
\end{remark}

A key feature of the CHE system is its relation to generalized geometry. Indeed, García-Fernández and González Molina showed that a CHE solution induces a generalized Ricci-flat metric on the associated string algebroid for the divergence operator determined by the Lee form \cite[Remark~5.7]{Garcia-Fernandez2025}. We state \cite[Proposition~5.6]{Garcia-Fernandez2025} using our sign conventions (see Appendix~\ref{sec:sign:conventions}).

\begin{proposition}
    Let $(P,K,\pdi{\cdot,\cdot}_\fk)\to M^{2n}$ be as above. If $((g,J,\omega),\theta)$ solves the coupled Hermitian--Einstein system \eqref{eq:coupled:Hermitian-einstein:syst}, then $((g,J,\omega),\theta)$ solves the equations
    \begin{align}\label{eq:generalized:Ricci:flatness}
        \Ric - \frac{1}{4}H^2 + \pdi{i_{e_i}F_\theta, i_{e_i}F_\theta}_\fk + \frac{1}{2}\mcal{L}_{\vtheta_\omega^{\sharp}}g &=0 \nonumber\\
        d^{*}H - d\vtheta_\omega + \vtheta_\omega^\sharp\iprod H &=0 \\
        d^{\theta *}F_\theta + *\pts{F_\theta\wedge *H} + \vtheta_\omega^\sharp\iprod F_\theta &= 0 , \nonumber
    \end{align}
    where $\Ric$ is the Riemannian Ricci tensor and $H= d^c\omega$ is the Bismut torsion, with $(H^2)_{ij}\defeq H^{\mu\nu}{}_{i} H_{\mu\nu j}$.
\end{proposition}

The Hermitian--Yang--Mills condition in the CHE system already implies the torsion Yang--Mills equation, as shown in \cite[Lemma~5.3]{Garcia-Fernandez2025}.

\begin{lemma}
    Let $(P,K,\pdi{\cdot,\cdot}_\fk)\to(M^{2n},g,J,\omega)$ be a principal $K$-bundle over a Hermitian manifold. Let $\theta$ be a connection 1-form on $P$ satisfying
    \begin{equation*}
        F_\theta = F_\theta^{1,1}
        \qandq
        F_\theta\wedge\omega^{n-1} = \dfrac{z}{n}\tensor\omega^n ,
    \end{equation*}
    where $z$ is a central element in the Lie algebra $\mfrak{k}$. Then the following equation holds 
    \begin{equation*}
        d^{\theta *}F_\theta + *\pts{F_\theta\wedge *d^c\omega} + \vtheta_\omega^\sharp\iprod F_\theta = 0 .
    \end{equation*}
\end{lemma}

\medskip

\begin{remark}[$\SU(4)$-structures and the heterotic $\Spin(7)$ system]\label{rmk:SU4:heterotic:Spin7}
    In real dimension eight, an $\SU(4)$-structure consists of a $\U(4)$-structure $(g,J,\omega)$ together with a complex volume form $\Psi\in\Omega^{4,0}(M)$.  In the coframe used to define $\omega_0$ above, the model is
    \begin{equation*}
        \Psi_0=z^1\wedge z^2\wedge z^3\wedge z^4,
        \qquad z^k=e^{2k-1}-ie^{2k}.
    \end{equation*}
    Its normalisation is
    \begin{equation*}
        \Psi\wedge\fecho{\Psi}=16\vol_M=\frac{2}{3}\omega^4.
    \end{equation*}
    Through the inclusion $\SU(4)\subset\Spin(7)$, these data induce a $\Spin(7)$-structure given by the Cayley form
    \begin{equation*}
        \Omega=\frac{1}{2}\omega^2+\Re\Psi.
    \end{equation*}

    Suppose that $((g,J,\omega),\theta)$ solves the coupled Hermitian--Einstein system with $z=0$ and that $\nabla^B\Psi=0$. Then $\nabla^B\Omega=0$, which implies that $H_\Omega= H_B = d^c\omega$ by uniqueness of the characteristic connection $\nabla^+ = \nabla^g + \frac{1}{2}g^{-1}H_\Omega$ of a $\Spin(7)$-structure \cite[Theorem~1.1]{Ivanov2004}. Thus, the heterotic Bianchi identity for the $\Spin(7)$-torsion 3-form is satisfied:
    \begin{equation*}
        dH_\Omega
        = dH_B 
        =\pdi{F_\theta\wedge F_\theta}_\fk .
    \end{equation*}
    Moreover, since $F_\theta$ is of type $(1,1)$, the Hermitian--Yang--Mills equation with $z=0$ implies that $\theta$ is an $\SU(4)$-instanton and hence a $\Spin(7)$-instanton. Thus, $(\Omega,\theta)$ satisfies the heterotic $\Spin(7)$ system:
    \begin{equation*}
        \nabla^+\Omega = 0,
        \quad F_\theta\iprod\Omega=-F_\theta,
        \quad dH_\Omega = \pdi{F_\theta\wedge F_\theta}_\fk.
    \end{equation*}
   If the Lee form of $\Omega$ is exact, these data give a solution of the heterotic $\Spin(7)$ system with a globally defined dilaton \cite[Theorem~9.1]{Ivanov2004}. Thus, coupled Hermitian--Einstein solutions admitting such an $\SU(4)$-structure provide a route to the heterotic $\Spin(7)$ system. We do not develop this eight-dimensional case here, but leave it for further work.
\end{remark}

\subsection{Almost contact metric and Sasakian structures}\label{subsec:almost:contact}

We now recall the odd-dimensional geometric structures that will serve as building blocks for our construction, following \cite{Andrada2024, Agricola2006}. We begin with almost contact metric structures and the Sasakian condition. We then introduce the $\eta$-Einstein condition and distinguish the positive, null and negative cases according to their Einstein constants. The class of $\eta$-Einstein manifolds will play a central role in the classification in \S~\ref{sec:construction}: the central Bismut--Ricci equation forces the Sasakian factors to be $\eta$-Einstein, while the heterotic Bianchi identity imposes further restrictions depending on their dimensions. 

\bigskip

An \emph{almost contact metric structure} on a manifold $M^{2n+1}$ is a tuple $(\Phi, \xi,\eta, g)$ consisting of a $(1,1)$-tensor $\Phi$, a vector field $\xi$ (called the \emph{Reeb field}), a 1-form $\eta$ and a Riemannian metric $g$ satisfying
\begin{equation}\label{eq:def:alm:contact:metric}
    \begin{gathered}
        \Phi^2 = -\id + \eta\tensor\xi
        , \quad
        \eta(\xi)=1 
        ,\quad
        \Phi(\xi)=0
        ,\quad
        \eta\circ\Phi=0
        ,\\
        g(\Phi X,\Phi Y) = g(X,Y) - \eta(X)\eta(Y) 
        , \quad 
        X,Y\in\mfrak{X}(M)
        .
    \end{gathered}
\end{equation}

The compatibility condition of the metric $g$ and the almost contact structure $(\Phi,\xi,\eta)$ in \eqref{eq:def:alm:contact:metric} implies that
\begin{equation*}
    g(\Phi X, Y) = -g(X,\Phi Y)
    , \quad
    g(\xi, X) = \eta(X) 
    ,\quad
    X,Y\in \mfrak{X}(M).
\end{equation*} 
In particular, the tangent bundle of $M$ splits orthogonally as
\begin{equation*}
    TM= \mathcal{H}\oplus\pdi{\xi}
    \qwhereq
    \mcal{H}\defeq\operatorname{Im}\Phi= \ker\eta = \pdi{\xi}^\perp.
\end{equation*}

Equivalently, an almost contact metric structure is a $\U(n)\times\{1\}$-structure, with $\U(n)\times\{1\}\subset\SO(2n+1)$. The vector field $\xi$ singles out a unit direction, and $\Phi$ restricts to an almost complex structure on the hyperplane distribution $\cH$ \cite{Agricola2006}.

By analogy with $\U(n)$-structures, we define the \emph{fundamental 2-form} on $M$ by
\begin{equation}\label{eq:fundamental:2:form:contact}
    \omega(\cdot,\cdot)\defeq g(\cdot, \Phi\cdot).
\end{equation}

The \emph{Nijenhuis tensor} $N_\Phi$ of the almost contact metric structure is the tensor 
\begin{equation*}
    N_\Phi(X,Y)
    \defeq [\Phi X,\Phi Y] - \Phi[\Phi X,Y] - \Phi[X,\Phi Y] + \Phi^2[X,Y] + d\eta(X,Y)\xi ,
\end{equation*}
and the almost contact metric structure is called \emph{normal} if $N_\Phi \equiv 0$.

A normal almost contact metric manifold $(M^{2n+1},\Phi,\xi,\eta,g)$ is called \emph{Sasakian} if 
\begin{equation*}
    d\eta=2\omega,
\end{equation*}
where $\omega$ is the fundamental 2-form \eqref{eq:fundamental:2:form:contact}. In particular, $\eta$ is a contact form, in the sense that $\eta\wedge\pts{d\eta}^n$ is a volume form. 

The normality condition $N_\Phi\equiv 0$ makes $\Phi$ an integrable transverse complex structure on $\cH$. A Sasakian structure therefore admits a locally defined Riemannian submersion $\pi:(M,g)\to (N,g_N)$ along $\cV\defeq\pdi{\xi}$, and the projection of $\Phi$ under $\pi$ induces a Kähler structure on $N$.

We also recall a property of Sasakian structures concerning connections with skew-symmetric torsion. By \cite[Proposition~7.1]{Friedrich2002b}, every Sasakian manifold $(M^{2n+1}, \Phi, \xi, \eta, g)$ admits a unique metric connection with totally skew-symmetric torsion $H_{\Phi}$
\begin{equation*}
    \nabla^+ = \nabla^g+\frac{1}{2}g^{-1}H_\Phi
    \qwithq
    H_{\Phi}=\eta\wedge d\eta 
\end{equation*}
such that
\begin{equation*}
    \nabla^+\eta=0,
    \quad
    \nabla^+\Phi=0
    \qandq
    \nabla^+H_\Phi=0.
\end{equation*}
Thus, Sasakian manifolds provide examples of non-integrable geometries with a parallel torsion 3-form \cite{Agricola2006}.

\begin{definition}\label{def:eta:einstein}
        A Sasakian manifold $(S^{2n+1},\Phi,\xi,\eta,g)$ is called \emph{$\eta$-Einstein} if there are constants $\lambda,\nu\in\R$ such that
    \begin{equation*}
        \Ric = \lambda g+ \nu \eta\tensor\eta ,
        \qwithq \lambda + \nu = 2n.
    \end{equation*}
    We will say that an $\eta$-Einstein Sasakian manifold $(S,\Phi,\xi,\eta,g)$ is
    \begin{enumerate}[(1)]
        \item \emph{positive} when $\lambda>-2$;
        \item \emph{negative} when $\lambda<-2$;
        \item \emph{null} when $\lambda=-2$.
    \end{enumerate}
    In particular, a positive $\eta$-Einstein Sasakian manifold with $\lambda=2n$ is called \emph{Sasaki--Einstein}.
\end{definition}

\subsubsection{$\cD$-homothetic deformations}\label{parag:D:homothetic:deformations}

Given a Sasakian manifold $(S,\Phi,\xi,\eta,g)$, we consider the transformation
\begin{equation*}
    \Phi'=\Phi ,
    \quad
    g'= s\,g + s(s-1)\,\eta\tensor\eta,
    \quad
    \xi' = s^{-1}\xi,
    \quad
    \eta' = s\,\eta ,
\end{equation*}
for any real constant $s>0$. Then $(\Phi',\xi',\eta',g')$ is again a Sasakian structure on $S$. This is called a \emph{${\cD}$-homothety} of the Sasakian structure. 

The following proposition describes its effect on the $\eta$-Einstein constants.

\begin{proposition}[{\cite[Proposition~6.17]{Andrada2024}}]
    Let $(S,\Phi,\xi,\eta,g)$ be a $(2n+1)$-dimensional Sasakian $\eta$-Einstein manifold with constants $(\lambda,\nu)$, and consider a $\cD$-homothetic structure $(\Phi',\xi',\eta',g')$ as above. Then $(S,\Phi',\xi',\eta',g')$ is also $\eta$-Einstein with constants
    \begin{equation*}
        \lambda' = \dfrac{\lambda+2-2s}{s},
        \quad
        \nu' = 2n-\dfrac{\lambda+2-2s}{s} .
    \end{equation*}
    In particular,
    \begin{equation*}
        \lambda' + 2 = \frac{\lambda+ 2}{s},
    \end{equation*}
    so $\cD$-homotheties preserve the positive, negative and null types. Moreover, every positive $\eta$-Einstein Sasakian structure can be deformed into a Sasaki--Einstein structure.
\end{proposition}

\subsubsection{Homogeneous examples} 
We now recall some standard examples of $\eta$-Einstein Sasakian manifolds following \cite[\S~6.1]{Andrada2024}.

\begin{example}[Three-dimensional homogeneous examples]
    We use the following compact quotients of three-dimensional Lie groups, equipped with the left-invariant Sasakian structures of \cite[Example~6.23, Table~1]{Andrada2024}:
    \begin{equation*}
        \Ss^3/\Gamma,
        \quad
        H_3/\Gamma,
        \quad
        \tilde\SL(2,\R)/\Gamma,
    \end{equation*}
    where $\Gamma$ is a uniform lattice in the corresponding group. Throughout, $G/\Gamma$ denotes the quotient by the left action $\gamma\cdot g=\gamma g$, so that left-invariant tensors descend to the quotient. The three structures are respectively positive, null and negative $\eta$-Einstein, with $\lambda=2$, $-2$ and $-4$.
\end{example}

\begin{example}[A family of null $\eta$-Einstein Lie algebras]
    The $(2n+1)$-dimensional Heisenberg Lie algebra $\fh_{2n+1}$ carries a null $\eta$-Einstein Sasakian structure. More details can be found in \cite[Example~6.23]{Andrada2024}.
\end{example}

\begin{example}[Spheres and 3-Sasakian manifolds]
    Odd-dimensional spheres $\Ss^{2n+1}$ with $n\geq 2$ admit Sasaki--Einstein structures in infinitely many families \cite[Corollary~1.2]{Liu2025}. In dimension three, the standard Sasakian structure on $\Ss^3$ is Einstein and, in particular, is positive $\eta$-Einstein, with constants $(\lambda,\nu)=(2,0)$.

    A distinguished class of Sasaki--Einstein manifolds is given by 3-Sasakian manifolds \cite[Example~6.24]{Andrada2024}.
\end{example}

\subsubsection{Links of isolated singularities}
Links of isolated singularities provide further examples of $\eta$-Einstein Sasakian manifolds. We recall the weighted homogeneous construction following \cite[Example~6.25]{Andrada2024}; see also \cite{Boyer2006, Boyer2008, Calvo-Andrade2020}.

\bigskip

Consider the weighted $\C^\star$-action on $\C^{n+1}$ defined by
\begin{equation*}
    \lambda\cdot(z_0,\ldots,z_n)
    = (\lambda^{w_0}z_0,\ldots,\lambda^{w_n}z_n),
    \qquad \lambda\in\C^\star,
\end{equation*}
where $w_0,\ldots,w_n$ are positive integers with $\gcd(w_0,\ldots,w_n)=1$. A polynomial $f\in\C[z_0,\ldots,z_n]$ is called \emph{weighted homogeneous} of degree $d$ and weight vector $\bw=(w_0,\ldots,w_n)$ if
\begin{equation*}
    f(\lambda^{w_0}z_0,\ldots,\lambda^{w_n}z_n)
    =\lambda^d f(z_0,\ldots,z_n)
    \qquad\text{for all }\lambda\in\C^\star.
\end{equation*}
Assume that the hypersurface $\{f=0\}$ has an isolated singularity at the origin. Its link is defined by
\begin{equation*}
    K_f\defeq \{f=0\}\cap\Ss^{2n+1},
\end{equation*}
where $\Ss^{2n+1}$ is the unit sphere in $\C^{n+1}$. The link is a smooth manifold of real dimension $2n-1$ and is $(n-2)$-connected by the Milnor fibration theorem \cite{Milnor1969}. 

The weighted Sasakian structure on $\Ss^{2n+1}$ restricts to a Sasakian structure on $K_f$. In coordinates $z_i=x_i+\sqrt{-1}y_i$, its contact form and Reeb field are given by
\begin{equation*}
    \eta_\bw
    =\frac{\sum_{i=0}^n(x_i\,dy_i-y_i\,dx_i)}
            {\sum_{i=0}^n w_i(x_i^2+y_i^2)},
    \qquad
    \xi_\bw
    =\sum_{i=0}^n w_i\pts{x_i\partial_{y_i}-y_i\partial_{x_i}}
\end{equation*}
restricted to $K_f$.

\begin{theorem}[{\cite[Theorem~6.26 and Remark~6.27]{Andrada2024}}]
\label{thm:eta-einstein:links}
    Let $f$ be a non-degenerate weighted homogeneous polynomial of degree $d$ and weight vector $\bw$, and let $|\bw|= w_0+\cdots + w_n$. Consider the induced Sasakian structure on the link $K_f$.
    \begin{enumerate}[(1)]
        \item If $|\bw|=d$, then there exists a null $\eta$-Einstein structure on $K_f$;

        \item If $|\bw|< d$, then there exists a negative $\eta$-Einstein structure on $K_f$.
    \end{enumerate}
    The $\eta$-Einstein structures are obtained by suitably deforming the induced Sasakian structure. Moreover, in the case $|\bw|>d$, there are obstructions to the existence of positive $\eta$-Einstein structures on $K_f$.
\end{theorem}

A particular class of examples is given by the Brieskorn--Pham links. For positive integers $a_0,\cdots, a_n$, consider the polynomial  $f(z)= z_0^{a_0}+\cdots + z_n^{a_n}$ and denote its link by $K(a_0,\cdots, a_n)$. The weighted degree of $f$ is $d=\lcm(a_0,\cdots, a_n)$, with weights $w_j=d/a_j$. Consequently,
\begin{equation*}
    \frac{|\bw|}{d}= \sum_{j=0}^{n}\frac{1}{a_j}.
\end{equation*}
Theorem~\ref{thm:eta-einstein:links} therefore gives
\begin{enumerate}[(1)]
    \item $K(a_0,\cdots, a_n)$ admits a null $\eta$-Einstein structure when $\sum_i\frac{1}{a_i}=1$,

    \item $K(a_0,\cdots, a_n)$ admits a negative $\eta$-Einstein structure when $\sum_i\frac{1}{a_i}<1$.
\end{enumerate}

The homogeneous manifolds and the links above will be used in \S~\ref{subsec:Explicit:examples} to construct explicit examples of solutions.

\subsection{A 2-parameter family of Hermitian structures on the product of Sasakian manifolds}\label{subsec:prod:sasaki}

We recall the 2-parameter family of Hermitian structures on products of Sasakian manifolds following \cite{Andrada2024}. This family provides the geometric Ansatz underlying our construction in \S\ref{sec:construction}.

\bigskip

 Consider two Sasakian manifolds $(S_i,\Phi_i,\xi_i,\eta_i, g_i)$ of dimensions $2n_i+1$, $i=1,2$, and denote by $\Ric^i$ the Ricci curvature of $g_i$. On $S_1\times S_2$, we write $TS_i$ for the distribution tangent to the $i$-th factor and $\fX(S_i)$ for the space of its smooth sections.

 Set $n=n_1+n_2+1$. There is a two-parameter family of $\U(n)$-structures $(g_{a,b},J_{a,b})$ on $S_1\times S_2$, with $a\in \R$ and $b\in \R\menos \{0\}$, given by
\begin{equation*}
     \begin{aligned}
     J_{a,b}(X_1+X_2)
     = &\Phi_1X_1 - \pts{\dfrac{a}{b}\eta_1(X_1) + \dfrac{a^2+b^2}{b}\eta_2(X_2)}\xi_1 \\
     &+ \Phi_2X_2 + \pts{\dfrac{1}{b}\eta_1(X_1) + \dfrac{a}{b}\eta_2(X_2)}\xi_2 ,
 \end{aligned}
 \end{equation*}
 \begin{equation*}
      \begin{aligned}
     g_{a,b}(X_1+X_2, Y_1+ Y_2)
     = &g_1(X_1,Y_1) + a\pts{\eta_1(X_1)\eta_2(Y_2) + \eta_1(Y_1)\eta_2(X_2)} \\
     &+g_2(X_2,Y_2) + \pts{a^2+b^2 - 1}\eta_2(X_2)\eta_2(Y_2) , 
 \end{aligned}
 \end{equation*}
 where $X_i, Y_i \in \mfrak{X}(S_i)$. Therefore, the associated fundamental 2-form is given by
 \begin{align}\label{eq:fundamental:form:prod:sasakian}
     \omega_{a,b} = \omega_1 + \omega_2 - b\eta_1\wedge\eta_2 ,
     \qwithq \omega_{a,b}(\cdot,\cdot)\defeq g_{a,b}(\cdot, J_{a,b}\cdot),
 \end{align}
 where $\omega_i$ is given by \eqref{eq:fundamental:2:form:contact}. Since $d\eta_i= 2\omega_i$, we compute
 \begin{equation*}
     d\omega_{a,b} = -2b\pts{\omega_1\wedge\eta_2 - \eta_1\wedge\omega_2} .
 \end{equation*} 

With our convention $J_{a,b}\eta_i=-\eta_i\circ J_{a,b}$, we recover the identities in \cite[p.~19]{Andrada2024}
\begin{equation}\label{eq:action:of:Jab}
    J_{a,b}\omega_i = \omega_i,
    \quad
    J_{a,b}\ \eta_1 = \dfrac{a}{b}\eta_1 + \dfrac{a^2 + b^2}{b}\eta_2 , 
    \quad
    J_{a,b}\ \eta_2 = -\dfrac{1}{b}\eta_1 - \dfrac{a}{b}\eta_2 .
\end{equation}
The associated Lee form is computed in the proof of \cite[Proposition~5.5]{Andrada2024}. Since their convention normalises the Lee form by the factor $1/(n-1)$, whereas we use $\vtheta_\omega=-Jd^*\omega$, we obtain
\begin{equation}\label{eq:Lee:form:prod:sasaki}
    \vtheta_{a,b}=\vtheta_b
    =2b\pts{n_2\eta_1-n_1\eta_2}.
\end{equation}
In particular, the Lee form is independent of the parameter $a$.

By \cite[Proposition~3.2]{Andrada2024}, the $\U(n)$-structures $(g_{a,b},J_{a,b},\omega_{a,b})$ on $S_1\times S_2$ are in fact Hermitian. Consequently, $S_1\times S_2$ has the associated Bismut connection 
\begin{equation*}
    \nabla^B = \nabla^{g_{a,b}} + \frac{1}{2}g_{a,b}^{-1}H_{a,b},
\end{equation*}
whose torsion 3-form is given by \cite[eq.~6.3]{Andrada2024}
\begin{align}\label{eq:torsion:prod:sasakian}
    H_{a,b} = d^c\omega_{a,b} &= 2\pts{\omega_1\wedge\pts{\eta_1 + a\eta_2} + \omega_2\wedge\pts{a\eta_1 + (a^2+b^2)\eta_2} } .
\end{align}
Taking the exterior derivative, we obtain 
\begin{align*}
    dH_{a,b}= dd^c\omega_{a,b} &= 4\pts{\omega_1^{2} + 2a\omega_1\wedge\omega_2 + \pts{a^2 + b^2}\omega_2^2} .
\end{align*}
Furthermore, by \cite[Proposition~6.3]{Andrada2024}, the Bismut torsion $H_{a,b}$ is Bismut-parallel: 
\begin{equation*}
    \nabla^BH_{a,b} = 0.
\end{equation*}

We shall also use the dimension-dependent vanishing of powers of the fundamental forms of the Sasakian factors.

\begin{remark}\label{rmk:vanishing:power:omega}
    Let $(S_i, \Phi_i, \xi_i,\eta_i,g_i)$ be a Sasakian manifold of dimension $2n_i+1$, for $i=1,2$. Then the fundamental 2-form $\omega_i$ of each factor (see \eqref{eq:fundamental:2:form:contact}) satisfies $\omega_i^{p} = 0$ for all $p>n_i$.
\end{remark}

We next recall the explicit formula for the Bismut--Ricci form $\rho_B$ of the Hermitian structure $(g_{a,b},J_{a,b},\omega_{a,b})$, obtained in \cite[Theorem~6.12]{Andrada2024}.

\begin{theorem}\label{thm:bismut-ricci-form:prod:sasaki}
    Assuming $n_1\geq 1$ and $n_2\geq 1$, the Bismut--Ricci form $\rho_B$ associated with the Hermitian structure $(g_{a,b}, J_{a,b},\omega_{a,b})$ on $S_1\times S_2$ is given by
    \begin{align*}
        \rho_B(X_1,Y_1)
        &= \Ric^1(X_1,\Phi_1Y_1) - 2\pts{2n_1 + 2an_2 -1}\omega_1(X_1,Y_1) , \\
        \rho_B(X_1,Y_2) &= 0 , \\
        \rho_B(X_2,Y_2) 
        &= \Ric^2(X_2,\Phi_2Y_2) - 2\pts{2an_1 + 2(a^2 + b^2)n_2 -1}\omega_2(X_2,Y_2) ,
    \end{align*}
    where $X_i, Y_i \in \mfrak{X}(S_i)$ and $\Ric^i$ is the Riemannian Ricci tensor associated with $g_i$, for $i=1,2$.
\end{theorem}

As a consequence, Andrada and Tolcachier characterise when this family contains a CYT structure in terms of the $\eta$-Einstein types of the two Sasakian factors.

\begin{proposition}[{\cite[Theorem~6.19]{Andrada2024}}]
    Let $M=S_1\times S_2$ be the product of two Sasakian manifolds and assume $n_1\geq 1$, $n_2\geq 1$. Then, after possibly applying a $\cD$-homothety to each Sasakian structure, $M$ admits a CYT Hermitian structure of the form $(g_{a,b},J_{a,b})$ for some $a,b\in \R$, $b\neq 0$, if and only if $S_1$ and $S_2$ are $\eta$-Einstein and one of the following holds:
    \begin{enumerate}[i)]
        \item $S_1$ is positive and $S_2$ is arbitrary;

        \item $S_1$ is negative or null, and $S_2$ is positive.
    \end{enumerate}
\end{proposition}

In the special case where both factors are already Sasaki--Einstein, the parameters defining a CYT structure can be determined explicitly, without applying any $\mathcal D$-homothetic deformation.

\begin{proposition}[{\cite[Proposition~6.22]{Andrada2024}}]
    Let $S_1$ and $S_2$ be Sasaki--Einstein manifolds of dimensions $2n_1+1$ and $2n_2+1$, respectively, with $n_1,n_2\geq1$. Then $S_1\times S_2$ admits a CYT Hermitian structure $(g_{a,b},J_{a,b},\omega_{a,b})$ for the parameters
    \begin{equation*}
        a=-\frac{n_1-1}{2n_2},
        \qquad
        b^2=
        \frac{(n_1-1)(n_1+1)+2n_2(n_2+1)}
        {4n_2^2}.
    \end{equation*}
\end{proposition}

\begin{remark}
    The family $(g_{a,b},J_{a,b},\omega_{a,b})$ of $\U(n)$-structures can in fact be constructed on products of arbitrary almost contact metric manifolds, without assuming that the factors are Sasakian; see~\mbox{\cite[\S~3]{Andrada2024}}.\nobreak
\end{remark}

\section{The construction}\label{sec:construction}
In this section, we construct and classify solutions of the coupled Hermitian--Einstein system on products of two Sasakian manifolds. In \S\ref{sec:the:ansatz:considered}, we combine the family of Hermitian structures recalled in \S\ref{subsec:prod:sasaki} with a family of connections on a trivial principal torus bundle. We obtain these connections by adding constant linear combinations of the two contact forms to a flat connection. Their curvature is always of type $(1,1)$.

In \S\ref{subsec:applying:ansatz}, we analyse the three CHE equations in turn. The Hermitian--Yang--Mills equation determines the central element for each connection in the family (\S\ref{subsubsec:hym-equation}). The central Bismut--Ricci equation forces both Sasakian factors to be $\eta$-Einstein (\S\ref{subsubsec:central-bismut-ricci}), while the heterotic Bianchi identity imposes dimension-dependent algebraic restrictions on the connection parameters (\S\ref{subsubsec:heterotic-bianchi}).

In \S\ref{subsec:classification:solutions}, we combine these conditions to classify the solutions in terms of the Gram matrix of the connection parameters (Theorem~\ref{theorem:classification:solutions}). By varying the Hermitian parameters and allowing independent $\cD$-homotheties of the factors, we obtain the existence criterion in Theorem~\ref{theorem:main}. We also classify the solutions with vanishing Bismut--Ricci form on the base in Corollary~\ref{cor:classification:CYT} and show in Remark~\ref{rmk:Hull:Strominger} that none of the CHE solutions in our Ansatz satisfies the Hull--Strominger system.

In \S\ref{subsec:bismut:parallel}, we study the induced pseudo-Hermitian structure on the total space when $m$ is even and prove that its Bismut torsion is parallel for every connection in the family. We conclude in \S\ref{subsec:Explicit:examples} with explicit examples illustrating the four cases of the classification.

\subsection{The Ansatz}\label{sec:the:ansatz:considered}

Let $(S_i,\Phi_i,\xi_i,\eta_i,g_i)$, $i=1,2$, be Sasakian manifolds of dimensions $2n_i+1$, with $n_i\geq1$, and set
\begin{equation*}
    M^{2n}=S_1\times S_2
        \qwhereq n=n_1+n_2+1.
\end{equation*}
We equip $M$ with a Hermitian structure $(g_{a,b},J_{a,b},\omega_{a,b})$ from the two-parameter family introduced in \S\ref{subsec:prod:sasaki}, where $a\in\mathbb R$ and $b\in\mathbb R\setminus\{0\}$.

Let $K=(\mathbb S^1)^m$ be an $m$-torus and consider the trivial principal $K$-bundle
\begin{equation*}
    K\cdots P\defeq M\times K\xlongrightarrow{\pi}M.
\end{equation*}
Under the standard identification $\fu(1)\iso\R$, the Lie algebra $\fk$ of $K$ is identified with $\R^m$. We equip $\fk$ with the nondegenerate, bi-invariant, symmetric bilinear pairing
\begin{equation}\label{eq:pairing:ansatz}
    \pdi{\cdot,\cdot}_{\fk}
    =\alpha\pdi{\cdot,\cdot}_0,
    \qquad \alpha\in\R\setminus\{0\},
\end{equation}
where $\pdi{\cdot,\cdot}_0$ is the standard Euclidean inner product on $\mathbb R^m$ and $\{e_i\}_{i=1}^m$ denotes the standard orthonormal basis.

\begin{remark}
    Under the identification of $\R^m$ with the subspace of diagonal matrices in $\mathfrak{gl}(m,\R)$, this pairing corresponds to
    \begin{equation*}
        (A,B)\longmapsto\alpha\cdot\tr(AB).
    \end{equation*}
\end{remark}

Let $\pr_K:P=M\times K\to K$ denote the projection onto the torus factor. The pullback by $\pr_K$ of the Maurer--Cartan form of $K$ defines a flat connection $\theta_0$ on $P$. Writing $\mu_i$ for the pullback to $P$ of the Maurer--Cartan form of the $i$-th circle factor, we have
\begin{equation*}
    \theta_0=\sum_{i=1}^m\mu_i\tensor e_i.
\end{equation*}
Since $K$ is abelian, its adjoint action is trivial, so the adjoint bundle is canonically trivial. The difference of two connection 1-forms is horizontal and $K$-invariant. Thus, the space $\cA(P)$ of connection 1-forms is the affine space
\begin{equation*}
\cA(P)
=\theta_0 + \Omega^1_{\mathrm{hor}}(P,\fk)^K
\iso \theta_0 + \Omega^1(M,P\times_{\Ad}\fk)
\iso \theta_0+\Omega^1(M,\R^m),
\end{equation*}
where forms on $M$ are understood to be pulled back to $P$. We consider the following $2m$-parameter family of connections:
\begin{equation}\label{eq:family:connections}
    \theta=\sum_{i=1}^m\theta_i\tensor e_i,
    \qquad
    \theta_i\defeq\mu_i+k_i\eta_1+t_i\eta_2,
    \qquad k_i,t_i\in\mathbb R.
\end{equation}
We collect the coefficients into the vectors
\begin{equation*}
    k=(k_1,\ldots,k_m),
    \qquad t=(t_1,\ldots,t_m)\in\mathbb R^m,
\end{equation*}
so that $\theta=\theta_0+k\tensor\eta_1+t\tensor\eta_2$.

Since $K$ is abelian, the curvature of $\theta$ is given by $F_\theta=d\theta$. Using $d\mu_i=0$ and $d\eta_j=2\omega_j$, we obtain
\begin{equation}\label{eq:curvature:ansatz}
    F_\theta=2\sum_{i=1}^m(k_i\omega_1+t_i\omega_2)\tensor e_i.
\end{equation}
By \eqref{eq:action:of:Jab}, both $\omega_1$ and $\omega_2$ are invariant under $J_{a,b}$. Hence $J_{a,b}F_\theta=F_\theta$, so every connection in the family has curvature of type $(1,1)$.

\begin{remark}
    More general nondegenerate, bi-invariant, symmetric bilinear pairings on $\fk$ could also be considered. The scalar multiple of the Euclidean pairing chosen in \eqref{eq:pairing:ansatz} is sufficient for the present construction and simplifies the resulting equations.
\end{remark}

\subsection{Applying the Ansatz to the equations}\label{subsec:applying:ansatz}

We now determine for which values of $k,t\in\R^m$ the connection \eqref{eq:family:connections} and the Hermitian structure $(g_{a,b},J_{a,b},\omega_{a,b})$ solve the CHE system \eqref{eq:coupled:Hermitian-einstein:syst}.

\subsubsection{The Hermitian--Yang--Mills equation}\label{subsubsec:hym-equation}

We begin with the Hermitian--Yang--Mills equation, the first equation in \eqref{eq:coupled:Hermitian-einstein:syst}. Since the curvature is a linear combination of the fundamental forms $\omega_1$ and $\omega_2$, we can compute its wedge product with $\omega_{a,b}^{n-1}$ explicitly. The following identity determines the central element of the CHE system.

\begin{proposition}\label{prop:Hermitian-Einstein-instanton:prod:sasakian}
    Let $(S_i,\Phi_i,\xi_i,\eta_i,g_i)$, $i=1,2$, be Sasakian manifolds of dimensions $2n_i+1$, with $n_i\geq1$, and endow $M=S_1\times S_2$ with the Hermitian structure $(g_{a,b},J_{a,b},\omega_{a,b})$ recalled in \S\ref{subsec:prod:sasaki}. Set $n=n_1+n_2+1$. Then, for all $u,v\in\R$, we have
    \begin{equation*}
        (u\omega_1+v\omega_2)\wedge\omega_{a,b}^{n-1}
        =\frac{\pts{u\cdot n_1+v\cdot n_2}}{n}\,\omega_{a,b}^n,
    \end{equation*}
    where the forms $\omega_i$ are understood to be pulled back from the two factors to $M$.
\end{proposition}

\begin{proof}
    Since $\omega_i^p=0$ for $p>n_i$ and $n-2=n_1+n_2-1$, only two terms in the binomial expansion of $\pts{\omega_1+\omega_2}^{n-2}$ are nonzero. Thus
    \begin{align*}
        \pts{\omega_1+\omega_2}^{n-2}
        &=\sum_{j=0}^{n-2}\binom{n-2}{j}\omega_1^j\wedge\omega_2^{n-2-j}\\
        &=\binom{n-2}{n_1-1}\omega_1^{n_1-1}\wedge\omega_2^{n_2}
          +\binom{n-2}{n_1}\omega_1^{n_1}\wedge\omega_2^{n_2-1}.
    \end{align*}
    Taking the wedge product with $\omega_1+\omega_2$ and using Pascal's identity, we obtain
    \begin{align*}
        \pts{\omega_1+\omega_2}^{n-1}
        &=\pts{\binom{n-2}{n_1-1}+\binom{n-2}{n_1}}
          \omega_1^{n_1}\wedge\omega_2^{n_2}\\
        &=\binom{n-1}{n_1}\omega_1^{n_1}\wedge\omega_2^{n_2}.
    \end{align*}
    In particular, $\pts{\omega_1+\omega_2}^n=0$.

    Since $\omega_{a,b}=\omega_1+\omega_2-b\eta_1\wedge\eta_2$ and $\pts{\eta_1\wedge\eta_2}^2=0$, the binomial theorem gives
    \begin{equation*}
        \omega_{a,b}^{n-1}
        =\pts{\omega_1+\omega_2}^{n-1}
        -b(n-1)\pts{\omega_1+\omega_2}^{n-2}\wedge\eta_1\wedge\eta_2.
    \end{equation*}
    Taking the wedge product with $u\omega_1+v\omega_2$, we obtain
    \begin{align*}
        &\pts{u\omega_1+v\omega_2}\wedge\omega_{a,b}^{n-1}\\
        &\quad=-b(n-1)\pts{u\binom{n-2}{n_1-1}+v\binom{n-2}{n_1}}
          \omega_1^{n_1}\wedge\omega_2^{n_2}\wedge\eta_1\wedge\eta_2\\
        &\quad=-b(un_1+vn_2)\binom{n-1}{n_1}
          \omega_1^{n_1}\wedge\omega_2^{n_2}\wedge\eta_1\wedge\eta_2,
    \end{align*}
    where the last equality follows from the identities
    \begin{equation*}
        (n-1)\binom{n-2}{n_1-1}=n_1\binom{n-1}{n_1}
        \qquad\text{and}\qquad
        (n-1)\binom{n-2}{n_1}=n_2\binom{n-1}{n_1}.
    \end{equation*}
    On the other hand, the same expansion gives
    \begin{align*}
        \omega_{a,b}^n
        &=-bn\pts{\omega_1+\omega_2}^{n-1}\wedge\eta_1\wedge\eta_2\\
        &=-bn\binom{n-1}{n_1}
          \omega_1^{n_1}\wedge\omega_2^{n_2}\wedge\eta_1\wedge\eta_2.
    \end{align*}
    Comparing the two expressions, we conclude that
    \begin{equation*}
        \pts{u\omega_1+v\omega_2}\wedge\omega_{a,b}^{n-1}
        =\frac{\pts{u\cdot n_1+v\cdot n_2}}{n}\,\omega_{a,b}^n.
        \qedhere
    \end{equation*}
\end{proof}

Applying Proposition~\ref{prop:Hermitian-Einstein-instanton:prod:sasakian} to each component of the curvature \eqref{eq:curvature:ansatz} gives the following result.

\begin{corollary}\label{cor:Hermitian-Einstein-instanton:prod:sasakian}
    For the Ansatz in \S\ref{sec:the:ansatz:considered}, the curvature of $\theta$ satisfies the Hermitian--Yang--Mills equation
    \begin{equation*}
        F_\theta\wedge\omega_{a,b}^{n-1}
        =\frac{z}{n}\tensor\omega_{a,b}^n,
    \end{equation*}
    where the central element is
    \begin{equation}\label{eq:central:element}
        z=\sum_{i=1}^{m}z_i e_i\in\fz(\fk)=\fk\iso\R^m
        \qwithq z_i=2(k_i n_1+t_i n_2).
    \end{equation}
\end{corollary}

In particular, the first equation of the CHE system is satisfied for every connection in the family \eqref{eq:family:connections}, so no additional condition on the connection parameters is required at this stage.

\begin{remark}
    On the Sasakian product, both $\vtheta_b$ and $H_{a,b}$ are Bismut-parallel, and $d^*H_{a,b}=0$ \cite[Propositions~6.1 and~6.3, eq.~6.5]{Andrada2024}. Writing $g=g_{a,b}$ and $H=H_{a,b}$, we obtain
    \[
        (\nabla^g_X\vtheta_b)(Y)=\tfrac12 H(\vtheta_b^\sharp,X,Y),
        \qquad d\vtheta_b=\iota_{\vtheta_b^\sharp}H,
        \qquad \mathcal L_{\vtheta_b^\sharp}g=0.
    \]
    Hence $d^*H-d\vtheta_b+\iota_{\vtheta_b^\sharp}H=0$ throughout the family. By \cite[Lemma~5.3]{Garcia-Fernandez2025}, the Hermitian--Yang--Mills condition implies the torsion Yang--Mills equation. The form $\rho_B$ is of type $(1,1)$ by \cite[eq.~6.14]{Andrada2024}. If the Bianchi identity holds, the first identity in \cite[eq.~5.6]{Garcia-Fernandez2025} then yields
    \[
        \Ric_g-\tfrac14 H^2+\pdi{i_{e_i}F_\theta,i_{e_i}F_\theta}_{\fk}
        =-\bigl(\rho_B+\pdi{z,F_\theta}_{\fk}\bigr)(\cdot,J_{a,b}\cdot).
    \]
    The remaining metric equation in \eqref{eq:generalized:Ricci:flatness} is therefore equivalent to the central Bismut--Ricci equation.
\end{remark}

\subsubsection{The central Bismut--Ricci equation}\label{subsubsec:central-bismut-ricci}

We next impose the second equation of the CHE system, which we refer to as the \emph{central Bismut--Ricci equation},
\begin{equation*}
    \rho_B+\pdi{z,F_\theta}_{\fk}=0.
\end{equation*}
Pairing the central element in \eqref{eq:central:element} with the curvature in \eqref{eq:curvature:ansatz}, we obtain
\begin{align*}
    \pdi{z,F_\theta}_{\fk}
    &=2\alpha\sum_{i=1}^{m}z_i(k_i\omega_1+t_i\omega_2)\\
    &=4\alpha\sum_{i=1}^{m}(k_i n_1+t_i n_2)(k_i\omega_1+t_i\omega_2)\\
    &=4\alpha\left[
        \left(n_1\sum_{i=1}^{m}k_i^2+n_2\sum_{i=1}^{m}k_it_i\right)\omega_1
        +\left(n_1\sum_{i=1}^{m}k_it_i+n_2\sum_{i=1}^{m}t_i^2\right)\omega_2
    \right].
\end{align*}

The next proposition shows that the central Bismut--Ricci equation holds if and only if both Sasakian factors are $\eta$-Einstein with the prescribed constants.

\begin{proposition}\label{prop:central:Bismut-Ricci:eq}
    For the Ansatz in \S\ref{sec:the:ansatz:considered}, the central Bismut--Ricci equation is satisfied if and only if $S_1$ and $S_2$ are $\eta$-Einstein, with constants $(\lambda_1,\nu_1)$ and $(\lambda_2,\nu_2)$, respectively, such that $\nu_i=2n_i-\lambda_i$ and
    \begin{align*}
        \lambda_1
        &=4\left[
            (1-\alpha\norm{k}_0^2)n_1
            +(a-\alpha\pdi{k,t}_0)n_2
        \right]-2,\\
        \lambda_2
        &=4\left[
            (a-\alpha\pdi{k,t}_0)n_1
            +(a^2+b^2-\alpha\norm{t}_0^2)n_2
        \right]-2,
    \end{align*}
    where $k,t\in\R^m$ are the connection-parameter vectors in \eqref{eq:family:connections}, $\norm{\cdot}_0$ is the Euclidean norm, and $\alpha$ is the coupling constant in \eqref{eq:pairing:ansatz}.
\end{proposition}

\begin{proof}
    Using the formula for $\rho_B$ in Theorem~\ref{thm:bismut-ricci-form:prod:sasaki}, we restrict the central Bismut--Ricci equation to the horizontal distribution of $S_1$ and obtain
    \begin{align*}
        \Ric^1(X_1,\Phi_1Y_1)
        &=\left[2(2n_1+2an_2-1)
          -4\alpha\left(n_1\norm{k}_0^2+n_2\pdi{k,t}_0\right)\right]\omega_1(X_1,Y_1)\\
        &=\lambda_1\,\omega_1(X_1,Y_1),
    \end{align*}
    for horizontal vectors $X_1,Y_1$. Similarly, restricting the equation to the horizontal distribution of $S_2$, we obtain
    \begin{align*}
        \Ric^2(X_2,\Phi_2Y_2)
        &=\left[2(2an_1+2(a^2+b^2)n_2-1)
          -4\alpha\left(n_1\pdi{k,t}_0+n_2\norm{t}_0^2\right)\right]\omega_2(X_2,Y_2)\\
        &=\lambda_2\,\omega_2(X_2,Y_2).
    \end{align*}
    Since $\omega_i(X_i,Y_i)=g_i(X_i,\Phi_iY_i)$, these identities show that the restriction of the Ricci tensor of each factor to its horizontal distribution is $\lambda_i$ times the restricted metric. The standard Sasakian identities $\Ric^i(\xi_i,\cdot)=2n_i\eta_i$ then give
    \[
        \Ric^i=\lambda_i g_i+(2n_i-\lambda_i)\eta_i\otimes\eta_i,
    \]
    so each factor is $\eta$-Einstein with the stated constants. Conversely, if the factors are $\eta$-Einstein with these constants, the Bismut--Ricci formula in Theorem~\ref{thm:bismut-ricci-form:prod:sasaki} gives the central Bismut--Ricci equation.
\end{proof}

\subsubsection{The heterotic Bianchi identity}\label{subsubsec:heterotic-bianchi}

We finally consider the heterotic Bianchi identity, the third equation of the CHE system. Both terms in this equation have explicit expressions in terms of the fundamental forms $\omega_1$ and $\omega_2$, so the identity reduces to an algebraic relation among the connection parameters and the coefficients $a,b$ of the Hermitian structure. The resulting conditions depend on the dimensions of the Sasakian factors, since $\omega_i^2=0$ when $n_i=1$.

Taking the exterior derivative of \eqref{eq:torsion:prod:sasakian}, we obtain
\begin{equation*}
    dH_{a,b}=dd^c\omega_{a,b}
    =4\left(\omega_1^2+2a\,\omega_1\wedge\omega_2+(a^2+b^2)\omega_2^2\right).
\end{equation*}
On the other hand, using the curvature \eqref{eq:curvature:ansatz} and the pairing \eqref{eq:pairing:ansatz}, we obtain
\begin{align*}
    \pdi{F_\theta\wedge F_\theta}_{\fk}
    &=4\alpha\sum_{i,j=1}^{m}
      (k_i\omega_1+t_i\omega_2)\wedge(k_j\omega_1+t_j\omega_2)
      \pdi{e_i,e_j}_0\\
    &=4\alpha\sum_{i=1}^{m}
      \left(k_i^2\omega_1^2+2k_it_i\omega_1\wedge\omega_2+t_i^2\omega_2^2\right),
\end{align*}
where $\{e_i\}$ is orthonormal with respect to the Euclidean pairing. Hence the heterotic Bianchi identity 
\[dH_{a,b}-\pdi{F_\theta\wedge F_\theta}_{\fk}=0\]
is equivalent to
\begin{align}\label{eq:system:for:het:bianchi:prod:sasaki}
    &\pts{\alpha\sum_ik_i^2 - 1}\omega_1^2 
    + 2\pts{\alpha\sum_ik_it_i - a}\omega_1\wedge\omega_2 
    + \pts{\alpha\sum_it_i^2 - (a^2 + b^2)}\omega_2^2
    = 0 . 
\end{align}
For each $i$, the 4-form $\omega_i^2$ vanishes if and only if $S_i$ has dimension three. The product $\omega_1\wedge\omega_2$ is nonzero for all $n_1,n_2\geq1$. The nonzero terms lie in distinct summands of the decomposition of 4-forms by degree in each factor, so their coefficients must vanish separately. We therefore organise the classification by the dimensions of the two factors.

\subsection{Classification of solutions}\label{subsec:classification:solutions}

We now combine the central Bismut--Ricci equation with the heterotic Bianchi identity to classify the CHE solutions within our Ansatz. For $\eta$-Einstein Sasakian factors, these two equations depend on $k$ and $t$ only through their squared norms and mutual inner product.

We can therefore express both equations in terms of the Gram matrix of $k,t\in\R^m$. Throughout this subsection, we assume that $m\geq2$. Then a real symmetric $2\times2$ matrix is the Gram matrix of a pair of vectors in $\R^m$ if and only if it is positive semidefinite. The dimension-dependent vanishing of $\omega_1^2$ and $\omega_2^2$ leads to four cases, which we treat separately.

Write $k=(k_1,\ldots,k_m)$ and $t=(t_1,\ldots,t_m)$ for the connection-parameter vectors in \eqref{eq:family:connections}, and denote the Euclidean norm and inner product on $\R^m$ by $\norm{\cdot}_0$ and $\pdi{\cdot,\cdot}_0$. The heterotic Bianchi identity \eqref{eq:system:for:het:bianchi:prod:sasaki} becomes
\begin{equation}\label{eq:classification:Bianchi}
    (\alpha\norm{k}_0^2-1)\omega_1^2
    +2(\alpha\pdi{k,t}_0-a)\omega_1\wedge\omega_2
    +(\alpha\norm{t}_0^2-a^2-b^2)\omega_2^2=0.
\end{equation}
By Proposition~\ref{prop:central:Bismut-Ricci:eq}, the central Bismut--Ricci equation holds if and only if both factors are $\eta$-Einstein with constants 
\begin{align}
    \lambda_1
    &=4\left[(1-\alpha\norm{k}_0^2)n_1
       +(a-\alpha\pdi{k,t}_0)n_2\right]-2,
       \label{eq:classification:lambda:1}\\
    \lambda_2
    &=4\left[(a-\alpha\pdi{k,t}_0)n_1
       +(a^2+b^2-\alpha\norm{t}_0^2)n_2\right]-2.
       \label{eq:classification:lambda:2}
\end{align}
Thus, the relevant Gram matrix is
\begin{equation*}
    G(k,t)=
    \begin{pmatrix}
        \norm{k}_0^2&\pdi{k,t}_0\\
        \pdi{k,t}_0&\norm{t}_0^2
    \end{pmatrix}
    =
    \begin{pmatrix}
        A&C\\
        C& B
    \end{pmatrix}.
\end{equation*}
By the parameter space we mean the set of ordered pairs $(k,t)$ that yield a CHE solution for the given Sasakian structures and fixed $a$, $b$ and $\alpha$.

\begin{theorem}\label{theorem:classification:solutions}
    Consider the Ansatz $(P,K,\pdi{\cdot,\cdot}_{\fk},\theta)\to(M,g_{a,b},J_{a,b},\omega_{a,b})$ of \S\ref{sec:the:ansatz:considered}, with $K=(\Ss^1)^m$, $m\geq2$. Suppose that $S_1$ and $S_2$ are $\eta$-Einstein Sasakian manifolds with constants $\lambda_1$ and $\lambda_2$, respectively. For fixed $a$, $b$ and $\alpha$, the following four cases characterise the pairs $(k,t)$ for which the CHE system holds.
    \begin{enumerate}[1)]
        \item If $n_1=n_2=1$, set
        \begin{equation*}
            A=\frac{2-\lambda_1}{4\alpha},
            \qquad
            B=\frac{4(a^2+b^2)-\lambda_2-2}{4\alpha},
            \qquad
            C=\frac{a}{\alpha}.
        \end{equation*}
        Solutions exist if and only if
        \begin{equation*}
            A\geq0,\qquad B\geq0,\qquad AB-C^2\geq0.
        \end{equation*}
        Equivalently,
        \begin{equation*}
            A\geq 0, \qquad B\geq 0, \qquad 
            (2-\lambda_1)(4(a^2+b^2)-\lambda_2-2)\geq16a^2.
        \end{equation*}
        The parameter space consists of all pairs $(k,t)\in\R^m\times\R^m$ satisfying
        \begin{equation*}
            \norm{k}_0^2=A,
            \qquad \pdi{k,t}_0=C,
            \qquad \norm{t}_0^2=B.
        \end{equation*}
        More explicitly, if $\alpha>0$, solutions exist if and only if
        \begin{equation*}
            \lambda_1\leq2,
            \qquad \lambda_2\leq4(a^2+b^2)-2,
            \qquad
            (2-\lambda_1)(4(a^2+b^2)-\lambda_2-2)\geq16a^2.
        \end{equation*}
        If $\alpha<0$, solutions exist if and only if
        \begin{equation*}
            \lambda_1\geq2,
            \qquad \lambda_2\geq4(a^2+b^2)-2,
            \qquad
            (2-\lambda_1)(4(a^2+b^2)-\lambda_2-2)\geq16a^2.
        \end{equation*}
        In the latter case, both factors are positive $\eta$-Einstein.

        \item If $n_1=1$ and $n_2\geq2$, solutions exist if and only if
        \begin{equation*}
            \alpha>0,
            \qquad \lambda_2=-2,
            \qquad
            \lambda_1\leq2-\frac{4a^2}{a^2+b^2}.
        \end{equation*}
        The parameter space consists of all $(k,t)\in\R^m\times\R^m$ satisfying
        \begin{equation*}
            \norm{k}_0^2=\frac{2-\lambda_1}{4\alpha},
            \qquad
            \pdi{k,t}_0=\frac{a}{\alpha},
            \qquad
            \norm{t}_0^2=\frac{a^2+b^2}{\alpha}.
        \end{equation*}
        In particular, $S_2$ is null $\eta$-Einstein.

        \item If $n_1\geq2$ and $n_2=1$, solutions exist if and only if
        \begin{equation*}
            \alpha>0,
            \qquad \lambda_1=-2,
            \qquad \lambda_2\leq4b^2-2.
        \end{equation*}
        The parameter space consists of all $(k,t)\in\R^m\times\R^m$ satisfying
        \begin{equation*}
            \norm{k}_0^2=\frac{1}{\alpha},
            \qquad
            \pdi{k,t}_0=\frac{a}{\alpha},
            \qquad
            \norm{t}_0^2=\frac{1}{\alpha}
            \left(a^2+b^2-\frac{\lambda_2+2}{4}\right).
        \end{equation*}
        In particular, $S_1$ is null $\eta$-Einstein.

        \item If $n_1,n_2\geq2$, solutions exist if and only if
        \begin{equation*}
            \alpha>0,
            \qquad \lambda_1=\lambda_2=-2.
        \end{equation*}
        The parameter space consists of all $(k,t)\in\R^m\times\R^m$ satisfying
        \begin{equation*}
            \norm{k}_0^2=\frac{1}{\alpha},
            \qquad
            \pdi{k,t}_0=\frac{a}{\alpha},
            \qquad
            \norm{t}_0^2=\frac{a^2+b^2}{\alpha}.
        \end{equation*}
        In particular, both factors are null $\eta$-Einstein.
    \end{enumerate}
\end{theorem}

\begin{proof}    
    We consider the four possible cases, using the fact that the prescribed Gram matrix is realised by vectors in $\R^m$ if and only if it is positive semidefinite.

    \paragraph{Case 1: $n_1=n_2=1$.}
    Since $\omega_1^2=\omega_2^2=0$, the Bianchi identity \eqref{eq:classification:Bianchi} reduces to
    \begin{equation*}
        \alpha\pdi{k,t}_0=a,
        \qquad\text{hence}\qquad
        \pdi{k,t}_0=C=\frac{a}{\alpha}.
    \end{equation*}
    Substituting this into \eqref{eq:classification:lambda:1}--\eqref{eq:classification:lambda:2} gives
    \begin{equation*}
        \norm{k}_0^2=\frac{2-\lambda_1}{4\alpha}=A
        \qandq
        \norm{t}_0^2=\frac{4(a^2+b^2)-\lambda_2-2}{4\alpha}=B.
    \end{equation*}
    The Gram matrix $G$ is positive semidefinite precisely when $A\geq0$, $B\geq0$ and $AB-C^2\geq0$. The last condition is equivalent to
    \begin{equation*}
        (2-\lambda_1)(4(a^2+b^2)-\lambda_2-2)\geq16a^2.
    \end{equation*}
    The inequalities for $A$ and $B$ give the stated bounds on $\lambda_1$ and $\lambda_2$ for each sign of $\alpha$. Since $m\geq2$, every positive semidefinite matrix of this size is realised by a pair of vectors in $\R^m$.

    \paragraph{Case 2: $n_1=1$ and $n_2\geq2$.}
    Here $\omega_1^2=0$, while $\omega_1\wedge\omega_2$ and $\omega_2^2$ are nonzero. Hence the Bianchi identity is equivalent to
    \begin{equation*}
        \alpha\pdi{k,t}_0=a
        \qandq \alpha\norm{t}_0^2=a^2+b^2.
    \end{equation*}
    Substitution into \eqref{eq:classification:lambda:1}--\eqref{eq:classification:lambda:2} yields
    \begin{equation*}
        \norm{k}_0^2=\frac{2-\lambda_1}{4\alpha}
        \qandq \lambda_2=-2.
    \end{equation*}
    Since $\alpha\norm{t}_0^2=a^2+b^2>0$, we have $\alpha>0$. The determinant of the prescribed Gram matrix is
    \begin{align*}
        \norm{k}_0^2\norm{t}_0^2-\pdi{k,t}_0^2
        &=\frac{1}{\alpha^2}
          \left(\frac{(2-\lambda_1)(a^2+b^2)}{4}-a^2\right).
    \end{align*}
    It is nonnegative if and only if
    \begin{equation*}
        \lambda_1\leq2-\frac{4a^2}{a^2+b^2}.
    \end{equation*}
    This condition also ensures $\norm{k}_0^2\geq0$. Thus it is necessary and sufficient for the Gram matrix to be positive semidefinite, and hence for the required vectors to exist.

    \paragraph{Case 3: $n_1\geq2$ and $n_2=1$.}
    In this case, $\omega_2^2=0$, whereas $\omega_1^2$ and $\omega_1\wedge\omega_2$ are nonzero. The Bianchi identity therefore gives
    \begin{equation*}
        \alpha\norm{k}_0^2=1
        \qandq \alpha\pdi{k,t}_0=a.
    \end{equation*}
    In particular, $\alpha>0$. Substituting these relations into \eqref{eq:classification:lambda:1}--\eqref{eq:classification:lambda:2} gives
    \begin{equation*}
        \lambda_1=-2
        \qandq
        \norm{t}_0^2=\frac{1}{\alpha}
        \left(a^2+b^2-\frac{\lambda_2+2}{4}\right).
    \end{equation*}
    The determinant of the Gram matrix is
    \begin{align*}
        \norm{k}_0^2\norm{t}_0^2-\pdi{k,t}_0^2
        &=\frac{1}{\alpha^2}
          \left(b^2-\frac{\lambda_2+2}{4}\right).
    \end{align*}
    Thus the Gram matrix is positive semidefinite if and only if $\lambda_2\leq4b^2-2$. This condition also ensures $\norm{t}_0^2\geq0$, and proves necessity and sufficiency.

    \paragraph{Case 4: $n_1,n_2\geq2$.}
    All three forms in \eqref{eq:classification:Bianchi} are nonzero and linearly independent, since they have distinct bidegrees on the product. The Bianchi identity is therefore equivalent to
    \begin{equation*}
        \alpha\norm{k}_0^2=1
        \qandq \alpha\pdi{k,t}_0=a
        \qandq \alpha\norm{t}_0^2=a^2+b^2.
    \end{equation*}
    In particular, $\alpha>0$, and substitution into \eqref{eq:classification:lambda:1}--\eqref{eq:classification:lambda:2} gives $\lambda_1=\lambda_2=-2$. Conversely, under these conditions the prescribed Gram matrix is
    \begin{equation*}
        G=\frac{1}{\alpha}
        \begin{pmatrix}
            1&a\\
            a&a^2+b^2
        \end{pmatrix},
        \qquad
        \det G=\frac{b^2}{\alpha^2}>0.
    \end{equation*}
    Hence $G$ is positive definite and is realised by a pair of vectors in $\R^m$. This completes the proof.
\end{proof}

Using Theorem~\ref{theorem:classification:solutions}, we now prove the existence criterion stated as Theorem~\ref{thm:main:existence} in the introduction.

\begin{theorem}\label{theorem:main}
    Let $S_1$ and $S_2$ be $\eta$-Einstein Sasakian manifolds of dimensions at least three. Fix $m\geq2$ and $\alpha\neq0$. After independent $\cD$-homothetic deformations of the factors, the Ansatz of \S\ref{sec:the:ansatz:considered} admits a coupled Hermitian--Einstein solution if and only if one of the following holds:
    \begin{enumerate}[(i)]
        \item $\alpha>0$, and every factor of dimension at least five is null $\eta$-Einstein;
        \item $\alpha<0$, and both factors are positive $\eta$-Einstein three-manifolds.
    \end{enumerate}
    Moreover, in either case, the connection can be chosen to be non-flat and the central element to be nonzero.
\end{theorem}

\begin{proof}
    Suppose first that a solution exists after independent $\cD$-homotheties, and write $\lambda_1$ and $\lambda_2$ for the constants of the deformed structures. If $n_i\geq2$ for some $i$, Cases~2--4 of Theorem~\ref{theorem:classification:solutions} imply that $\alpha>0$ and that every factor of dimension at least five is null $\eta$-Einstein. Thus condition~(i) holds. It remains to consider the case $n_1=n_2=1$. Here Case~1 allows both signs of $\alpha$. When $\alpha>0$, condition~(i) is automatically satisfied, since both factors are three-dimensional. When $\alpha<0$, the corresponding inequalities give
    \[
    \lambda_1\geq2,
    \qquad
    \lambda_2\geq4(a^2+b^2)-2>-2,
    \]
    where the last inequality follows from $b\neq0$. Hence both factors are positive $\eta$-Einstein. Finally, since the signs of $\lambda_i+2$ are preserved under $\mathcal D$-homothetic deformations, the necessity follows.

    Conversely, suppose first that $\alpha>0$ and every factor of dimension at least five is null $\eta$-Einstein. Set $a=0$. If $n_1=1$, apply a $\cD$-homothety if necessary to arrange $\lambda_1<2$. This is possible because $\lambda_1'=(\lambda_1+2)/s-2$, and null or negative factors already satisfy the inequality. If $n_2=1$, choose $b\neq0$ such that $4b^2>\lambda_2+2$. If $n_2\geq2$, any $b\neq0$ will work. In each of the four cases of Theorem~\ref{theorem:classification:solutions}, the resulting Gram matrix is diagonal and positive definite. Since $m\geq2$, it is realised by two nonzero orthogonal vectors $k,t\in\R^m$. Hence $z=2(n_1k+n_2t)\neq0$ by \eqref{eq:central:element}, so the Hermitian--Yang--Mills equation implies $F_\theta\neq0$.

    Finally, suppose that $\alpha<0$ and both factors are positive $\eta$-Einstein three-manifolds. We can choose independent $\cD$-homotheties so that both factors become Sasaki--Einstein, with $\lambda_1'=\lambda_2'=2$. Set $a=0$ and choose $0<b<1$. The conditions in Case~1 of Theorem~\ref{theorem:classification:solutions} then reduce to
    \[
        k=0,\qquad \norm{t}_0^2=\frac{1-b^2}{-\alpha}>0.
    \]
    Taking $t=\sqrt{(1-b^2)/(-\alpha)}\,e_2$, we obtain a CHE solution with $z=2t\neq0$ and $F_\theta=2\omega_2\tensor t\neq0$.
\end{proof}

\begin{corollary}\label{cor:classification:CYT}
    Consider the Ansatz of Theorem~\ref{theorem:classification:solutions}, with $K=(\Ss^1)^m$ and $m\geq2$. For a CHE solution in this Ansatz, the Bismut--Ricci form of the base vanishes if and only if $z=0$, or equivalently,
    \begin{equation*}
        n_1k+n_2t=0.
    \end{equation*}
    We classify such solutions for fixed Sasakian structures and fixed $a$, $b$ and $\alpha$ according to the dimensions of the two factors.
    \begin{enumerate}[1)]
        \item If $n_1=n_2=1$, such solutions exist if and only if
        \begin{equation*}
            \lambda_1=2+4a,
            \qquad
            \lambda_2=4(a^2+a+b^2)-2,
            \qquad -\frac{a}{\alpha}\geq0.
        \end{equation*}
        Their parameter space is
        \begin{equation*}
            \left\{(k,-k)\in\R^m\times\R^m:
            \norm{k}_0^2=-\frac{a}{\alpha}\right\}.
        \end{equation*}
        This space is diffeomorphic to $\Ss^{m-1}$ when $- a/\alpha>0$ and reduces to a single point when $a=0$.

        \item If $n_1=1$ and $n_2\geq2$, such solutions exist if and only if
        \begin{equation*}
            \alpha>0,
            \qquad \lambda_2=-2,
            \qquad a=-n_2(a^2+b^2),
            \qquad \lambda_1=2-4n_2^2(a^2+b^2).
        \end{equation*}
        Their parameter space is
        \begin{equation*}
            \left\{(-n_2t,t)\in\R^m\times\R^m:
            \norm{t}_0^2=\frac{a^2+b^2}{\alpha}\right\},
        \end{equation*}
        which is diffeomorphic to $\Ss^{m-1}$.

        \item If $n_1\geq2$ and $n_2=1$, such solutions exist if and only if
        \begin{equation*}
            \alpha>0,
            \qquad \lambda_1=-2,
            \qquad a=-n_1,
            \qquad \lambda_2=4b^2-2.
        \end{equation*}
        Their parameter space is
        \begin{equation*}
            \left\{(k,-n_1k)\in\R^m\times\R^m:
            \norm{k}_0^2=\frac{1}{\alpha}\right\},
        \end{equation*}
        which is diffeomorphic to $\Ss^{m-1}$.

        \item If $n_1,n_2\geq2$, there are no solutions with vanishing central element.
    \end{enumerate}
\end{corollary}

\begin{proof}
    If $z=0$, the central Bismut--Ricci equation gives $\rho_B=0$. Conversely, suppose that $\rho_B=0$. With the convention for $\Lambda_\omega$ adopted in \S\ref{subsec:U(n):structures}, the Hermitian--Yang--Mills equation reads $\Lambda_{\omega_{a,b}}F_\theta=z$. Contracting the central Bismut--Ricci equation with $\omega_{a,b}$ therefore gives
    \[
        0=\pdi{z,\Lambda_{\omega_{a,b}}F_\theta}_{\fk}
        =\pdi{z,z}_{\fk}=\alpha\norm{z}_0^2.
    \]
    Thus $z=0$ for either sign of $\alpha$, by \eqref{eq:pairing:ansatz}. By \eqref{eq:central:element}, the central element is
    \begin{equation*}
        z=2\sum_{\ell=1}^{m}(n_1k_\ell+n_2t_\ell)e_\ell.
    \end{equation*}
    Thus $z=0$ if and only if $n_1k+n_2t=0$. We examine the four cases.

    \paragraph{Case 1: $n_1=n_2=1$.}
    The condition $z=0$ gives $t=-k$. Hence $\pdi{k,t}_0=-\norm{k}_0^2$. Comparing this with the Gram data in Case~1 of Theorem~\ref{theorem:classification:solutions} gives
    \begin{equation*}
        \norm{k}_0^2=-\frac{a}{\alpha},
        \qquad
        \lambda_1=2+4a,
        \qquad
        \lambda_2=4(a^2+a+b^2)-2.
    \end{equation*}
    Such a vector $k$ exists precisely when $-a/\alpha\geq0$. Conversely, these conditions ensure that every pair $(k,-k)$ with the prescribed norm realises the required Gram data. The parameter space is a sphere when the inequality is strict and a point when $a=0$.

    \paragraph{Case 2: $n_1=1$ and $n_2\geq2$.}
    Here $z=0$ is equivalent to $k=-n_2t$. The classification theorem gives
    \begin{equation*}
        \norm{t}_0^2=\frac{a^2+b^2}{\alpha},
        \qquad
        \pdi{k,t}_0=\frac{a}{\alpha},
        \qquad \lambda_2=-2.
    \end{equation*}
    Since $\pdi{k,t}_0=-n_2\norm{t}_0^2$, we obtain $a=-n_2(a^2+b^2)$. Moreover, $\norm{k}_0^2=n_2^2\norm{t}_0^2$, which gives $\lambda_1=2-4n_2^2(a^2+b^2)$. As $a^2+b^2>0$, the condition $\norm{t}_0^2\geq0$ forces $\alpha>0$. Conversely, these conditions and any vector $t$ of the prescribed norm, with $k=-n_2t$, realise the Gram data. The parameter space is therefore diffeomorphic to $\Ss^{m-1}$.

    \paragraph{Case 3: $n_1\geq2$ and $n_2=1$.}
    The condition $z=0$ gives $t=-n_1k$. The classification theorem yields
    \begin{equation*}
        \norm{k}_0^2=\frac{1}{\alpha},
        \qquad
        \pdi{k,t}_0=\frac{a}{\alpha},
        \qquad \lambda_1=-2.
    \end{equation*}
    Hence $a=-n_1$. Comparing $\norm{t}_0^2=n_1^2/\alpha$ with the expression in Case~3 of the classification theorem gives $\lambda_2=4b^2-2$. The condition $\norm{k}_0^2\geq0$ forces $\alpha>0$. Conversely, any $k$ of norm $1/\sqrt{\alpha}$, together with $t=-n_1k$, realises the prescribed Gram data. This parameter space is diffeomorphic to $\Ss^{m-1}$.

    \paragraph{Case 4: $n_1,n_2\geq2$.}
    The Gram matrix in Case~4 of the classification theorem has determinant
    \begin{equation*}
        \norm{k}_0^2\norm{t}_0^2-\pdi{k,t}_0^2
        =\frac{b^2}{\alpha^2}>0.
    \end{equation*}
    Thus $k$ and $t$ are linearly independent, whereas $n_1k+n_2t=0$ would make them linearly dependent. Hence no solution with $z=0$ exists in this case.
\end{proof}

\begin{remark}[The Hull--Strominger system and CHE solutions]\label{rmk:Hull:Strominger}
    González Molina proved in \cite[Proposition~6.1.5]{GonzalezMolina2024} that, on a compact simply connected complex manifold $(M,J)$ of complex dimension $n$ endowed with a nowhere-vanishing holomorphic $(n,0)$-form $\Psi$, every CHE solution $((g,J,\omega),\theta)$ with $z=0$ solves the Hull--Strominger system:
    \begin{equation}\label{eq:Hull-strominger:system}
        \begin{aligned}
            F_\theta\wedge\omega^{n-1}&=0,\\
            d\pts{\norm{\Psi}_\omega\omega^{n-1}} &=0,\\
            dd^c\omega - \pdi{F_\theta\wedge F_\theta}_\fk &=0,
        \end{aligned}
    \end{equation}
    where $\norm{\cdot}_\omega$ denotes the pointwise norm on complex differential forms induced by $g$. It is therefore natural to ask whether the solutions obtained in Corollary~\ref{cor:classification:CYT} also solve this system.

   The second equation of \eqref{eq:Hull-strominger:system}, namely the conformally balanced condition, implies that the Lee form is exact. Indeed, with our convention $\omega(\cdot,\cdot)=g(\cdot,J\cdot)$, the equivalent condition in the second line of \cite[eq.~1.1]{Garcia-Fernandez2026} reads
    \begin{equation*}
        d^*\omega + d^c\log\norm{\Psi}_\omega=0.
    \end{equation*}
    Since $d^cf=Jdf$ for any function $f$ and $\vtheta_\omega=-Jd^*\omega$, applying $J$ to both sides yields $\vtheta_\omega=-d\log\norm{\Psi}_\omega$.

    In our Ansatz, however, the Lee form is never closed. Indeed, by \eqref{eq:Lee:form:prod:sasaki} and $d\eta_i=2\omega_i$, we have
    \begin{equation*}
        d\vtheta_b=4b\pts{n_2\omega_1-n_1\omega_2}\neq0,
    \end{equation*}
    since $b\neq0$ and $n_1,n_2\geq1$. Thus none of the CHE solutions in our Ansatz solves the Hull--Strominger system.

    Moreover, if $M$ is compact, the canonical bundle of $(M,J_{a,b})$ is not holomorphically trivial for any of the solutions in Corollary~\ref{cor:classification:CYT}. Otherwise, $(M,J_{a,b})$ would admit a nowhere-vanishing holomorphic $(n,0)$-form. Since $\rho_B=0$, the metric would then be conformally balanced by the proof of \cite[Theorem~4.1]{Fino2004}, contradicting $d\vtheta_b\neq0$.
\end{remark}

\subsection{Bismut-parallel torsion on the total space}\label{subsec:bismut:parallel}

We use the construction of García-Fernández, González Molina and Streets \cite[Sections~5.1--5.2]{Garcia-Fernandez2026} to relate the coupled Hermitian--Einstein equations on the base to the Bismut--Hermitian--Einstein equations on the total space. For our torus-bundle Ansatz, we prove that the lifted Bismut torsion is parallel for every connection in the family, whether or not the base data solve the CHE system.

\bigskip

Let $(M,g,J,\omega)$ be a Hermitian manifold, and let $K$ be an even-dimensional compact Lie group whose Lie algebra $\fk$ is endowed with a nondegenerate, bi-invariant, symmetric bilinear pairing $\pdi{\cdot,\cdot}_{\fk}$. Let $g_K$ be the bi-invariant metric on $K$ induced by $-\pdi{\cdot,\cdot}_{\fk}$. Assume that $K$ carries a left-invariant integrable complex structure $J_K$ orthogonal with respect to $g_K$. Let
\[
    \pi:(P,K; \pdi{\cdot,\cdot}_\fk, \theta)\longrightarrow (M,g,J,\omega)
\]
be a principal $K$-bundle with a connection $\theta$, whose curvature is of type $(1,1)$. We identify the vertical bundle $VP$ with $P\times\fk$ via fundamental vector fields and write $HP=\ker\theta$. Thus we have the maps
\[
    \theta^\perp:\pi^*TM\longrightarrow HP,
    \qquad
    \theta:TP\longrightarrow\fk,
\]
where $\theta^\perp$ is the horizontal lift, given by the inverse of $\pi_*|_{HP}:HP\xrightarrow{\iso}\pi^*TM$. We suppress pullbacks by $\pi$ when no confusion can arise. 

With the normalisation of \cite[eqs.~5.2 and~5.3]{Garcia-Fernandez2026}, the Chern--Simons 3-form of $\theta$ and its exterior derivative are given by
\[
    CS(\theta)
    =-\frac16\pdi{\theta\wedge[\theta\wedge\theta]}_{\fk}
      +\pdi{F_\theta\wedge\theta}_{\fk},
    \qwithq
    dCS(\theta)=\pdi{F_\theta\wedge F_\theta}_{\fk}.
\]
The induced metric, almost complex structure and fundamental 2-form on $P$ are given by
\begin{align*}
    \overline g&=\pi^*g+g_K(\theta\cdot,\theta\cdot),\\
    \overline J&=\theta^\perp J\pi_*+J_K\circ\theta,\\
    \overline\omega&=\pi^*\omega
        +\frac12\pdi{(J_K\circ\theta)\wedge\theta}_{\fk}.
\end{align*}
The condition $F_\theta^{0,2}=0$ ensures that $\overline J$ is integrable \cite[Definition~5.8 and Lemma~5.9]{Garcia-Fernandez2026}.

\begin{remark}[The sign of the lifted fundamental form]
\label{rmk:lifted:fundamental:form}
    Recall that García-Fernández, González Molina and Streets use the convention $\omega_+=g(J\cdot,\cdot)$ \cite[Definition~4.3]{Garcia-Fernandez2026}, whereas we follow Andrada and Tolcachier \cite[eq.~5.2]{Andrada2024} and use $\omega_-=g(\cdot,J\cdot)=-\omega_+$. Consequently, both $\omega$ and $\overline\omega$ change sign, so that \cite[eq.~5.17]{Garcia-Fernandez2026} becomes, in our convention,
    \begin{equation*}
        \overline\omega
        =\pi^*\omega
        -\frac12\pdi{\overline J\theta\wedge\theta}_{\fk}.
    \end{equation*}
    The complex structure $J_K$ acts on the values of $\theta$, whereas $\overline J$ acts on its 1-form components. By definition of $\overline J$, we have $\theta\circ\overline J=J_K\circ\theta$. Our convention for 1-forms therefore gives, for $U\in TP$,
    \[
        (\overline J\theta)(U)=-\theta(\overline JU)=-J_K(\theta(U)).
    \]
    Thus, we recover the expression for $\overline\omega$ given above. See also Appendix~\ref{sec:sign:conventions}.
\end{remark}

In our convention, the computation in the proof of \cite[Proposition~5.10]{Garcia-Fernandez2026} gives the torsion of the lifted Bismut connection $\overline\nabla^B$ as
\begin{equation}\label{eq:total:space:bismut:torsion}
    \overline H_B=d^c\overline\omega=\pi^*H_B-CS(\theta).
\end{equation}
Taking the exterior derivative gives
\begin{equation}\label{eq:total:space:bismut:closedness}
    d\overline H_B
    =\pi^*\left(dH_B-\pdi{F_\theta\wedge F_\theta}_{\fk}\right).
\end{equation}
If the Bianchi identity holds, we also obtain from \cite[Proposition~5.10]{Garcia-Fernandez2026}
\begin{align}
    \overline\rho_B
    &=\rho_B+\pdi{\Lambda_\omega F_\theta,F_\theta}_{\fk}
      +\pdi{d_\theta(\Lambda_\omega F_\theta)\wedge\theta}_{\fk}
      +\frac12\pdi{[\Lambda_\omega F_\theta,\theta]\wedge\theta}_{\fk},
    \label{eq:total:space:bismut:ricci}
\end{align}
where $\overline\rho_B$ is the Bismut--Ricci form on $P$. In either signature we use the real trace
\[
\overline\rho_B(V,W)=-\tfrac12\tr\bigl(\overline J\circ R_{\overline\nabla^B}
(V,W)\bigr).
\]
Switching conventions reverses the signs of $\overline\rho_B$, $\rho_B$ and $\Lambda_\omega F_\theta$, multiplying both sides of \eqref{eq:total:space:bismut:ricci} by $-1$. For a CHE solution, the Hermitian--Yang--Mills equation gives $\Lambda_\omega F_\theta=z$. The first two terms on the right then cancel by the central Bismut--Ricci equation. The remaining terms vanish because $z$ is constant and central. In either signature the lifted structure therefore satisfies
\begin{equation*}
    d\overline{H}_B=0
    \qandq
    \overline\rho_B=0.
\end{equation*}
For a positive definite metric these are the Bismut--Hermitian--Einstein equations. In indefinite signature, we refer to the same identities as their pseudo-Hermitian counterparts.

\subsubsection{The lifted structure in our Ansatz}

We now specialise to the Ansatz of \S\ref{sec:the:ansatz:considered}. Let $M=S_1\times S_2$ carry the Hermitian structure $(g_{a,b},J_{a,b},\omega_{a,b})$, and let $P=M\times K$ be the trivial principal $m$-torus bundle, where $m$ is even. We choose an orthogonal complex structure on $\fk\cong\R^m$ and extend it by left translations to $K$. The induced metric on the total space is then
\[
    \overline g=\pi^*g_{a,b}-\alpha\pdi{\theta\cdot,\theta\cdot}_0.
\]
In particular, it is positive definite when $\alpha<0$ and has signature $(2n,m)$ when $\alpha>0$. Write
\begin{equation*}
    \begin{aligned}
        \theta&=\sum_{j=1}^m\theta_j\tensor e_j,
        &\theta_j&=\mu_j+k_j\eta_1+t_j\eta_2,\\
        F_\theta&=\sum_{j=1}^m F_j\tensor e_j,
        &F_j&=2(k_j\omega_1+t_j\omega_2),
    \end{aligned}
\end{equation*}
where $\{e_j\}_{j=1}^m$ is the canonical basis of $\fk$, and forms on $M$ are understood to be pulled back to $P$. Since $K$ is abelian, its Chern--Simons 3-form simplifies to
\begin{equation}\label{eq:app:lifting:CS}
    CS(\theta)
    =\pdi{F_\theta\wedge\theta}_{\fk}
    =\alpha\sum_{j=1}^m F_j\wedge\theta_j.
\end{equation}
Substituting this expression into \eqref{eq:total:space:bismut:torsion}, we obtain
\begin{equation}\label{eq:app:lifting:H}
    \overline H_B=\pi^*H_{a,b}-\alpha\sum_{j=1}^m\pi^*F_j\wedge\theta_j.
\end{equation}

\paragraph{Parallel forms on the base.}
We begin with the parallelism properties of the Bismut connection $\nabla^B$ associated with $(g_{a,b},J_{a,b},\omega_{a,b})$. By \cite[Proposition~6.1]{Andrada2024}, this connection preserves the factor distributions $TS_1$ and $TS_2$. Thus, for any $X\in\fX(M)$ and $Y_i\in\fX(S_i)$,
\begin{equation*}
    \nabla^B_XY_i\in \fX(S_i),
    \quad i=1,2.
\end{equation*} 
Since $\nabla^B$ is metric and preserves both Reeb fields $\xi_1$ and $\xi_2$ by \cite[Proposition~6.1]{Andrada2024}, it also preserves their metric duals $\eta_1+a\eta_2$ and $a\eta_1+(a^2+b^2)\eta_2$. As $b\neq0$, it follows that
\begin{equation}\label{eq:base:parallel:etas}
    \nabla^B\eta_1=\nabla^B\eta_2=0.
\end{equation}
We next show that the fundamental forms of the two Sasakian factors are parallel as well.

\begin{lemma}\label{lemma:bismut:parallel:omegas}
    In the setting above,
    \begin{equation*}
        \nabla^B\omega_1=\nabla^B\omega_2=0.
    \end{equation*}
\end{lemma}

\begin{proof}
    Since the Bismut connection preserves $\omega_{a,b}$, we can use \eqref{eq:base:parallel:etas} and the expression for $\omega_{a,b}$ in \eqref{eq:fundamental:form:prod:sasakian} to obtain
    \begin{equation*}
        0=
        \nabla^B\omega_{a,b} =
        \nabla^B\pts{\omega_1 + \omega_2 -b\eta_1\wedge\eta_2}
        = \nabla^B\omega_1 + \nabla^B\omega_2,
        \quad \Longleftrightarrow\quad 
        \nabla^B\omega_1=-\nabla^B\omega_2.
    \end{equation*}
    Fix $X\in\fX(M)$. For $Y_1,Z_1\in\fX(S_1)$, we have
   \begin{equation*}
        (\nabla^B_X\omega_1)(Y_1,Z_1)
        =-(\nabla^B_X\omega_2)(Y_1,Z_1)
        =-X\pts{\omega_2(Y_1,Z_1)} + \omega_2(\nabla^B_XY_1,Z_1) + \omega_2(Y_1, \nabla^B_XZ_1)
        =0,
    \end{equation*}
    because $\omega_2$ vanishes on $TS_1\times TS_1$ and $\nabla^B$ preserves $TS_1$. If both arguments lie in $TS_2$, the same factor-preservation property and the fact that $\omega_1$ is supported on $TS_1$ show directly that the corresponding component of $\nabla^B\omega_1$ vanishes. Finally, a similar argument gives, for $Y_i\in\fX(S_i)$,
    \begin{align*}
        -\pts{\nabla^B_X\omega_2}(Y_1,Y_2)
        =\pts{\nabla^B_X\omega_1}(Y_1,Y_2)
        =X\pts{\omega_1(Y_1,Y_2)} - \omega_1(\nabla^B_XY_1, Y_2) - \omega_1(Y_1,\nabla^B_XY_2)
        =0.
    \end{align*}
    These three cases give $\nabla^B\omega_1=0$, and hence $\nabla^B\omega_2=0$ as well.
\end{proof}

\paragraph{The lifted Bismut connection.}
For a constant element $A\in\fk$, denote by $A^*$ the corresponding fundamental vertical vector field, so that $\theta(A^*)=A$. For vector fields $X,Y$ on $M$, write $X^h,Y^h$ for their horizontal lifts. The curvature identity gives
\begin{equation}\label{eq:horizontal:bracket}
    [X^h,Y^h]=[X,Y]^h-\bigl(F_\theta(X,Y)\bigr)^*,
\end{equation}
since
\begin{equation*}
    \pi_*([X^h,Y^h]) = [\pi_*X^h,\pi_*Y^h] = [X,Y]
    \qandq
    F_\theta(X,Y) = d\theta(X^h,Y^h) = -\theta([X^h,Y^h]).
\end{equation*}
The components of the torsion $\overline H_B$ in \eqref{eq:total:space:bismut:torsion} are
\begin{equation*}
    \begin{aligned}
    \overline H_B(X^h,Y^h,Z^h)&=H_{a,b}(X,Y,Z), \\
    \overline H_B(X^h,Y^h,A^*)
    &= -\alpha\sum_i \pts{F_i\wedge\theta_i}(X^h,Y^h, A^*)\\
    &= -\alpha\sum_i F_i(X,Y)\theta_i(A^*)
    =g_K(F_\theta(X,Y),A),
\end{aligned}
\end{equation*}
and the components with at least two vertical arguments vanish.

For each $A\in\fk$, define an endomorphism $\cF_A: TM\to TM$ by
\begin{equation}\label{eq:def:FA}
    g_{a,b}(\cF_A X,Y)
    =g_K(F_\theta(X,Y),A).
\end{equation}
With this notation, we can describe the lifted Bismut connection explicitly.

\begin{lemma}\label{lemma:lifting:bismut:connection}
    Let $X^h,Y^h$ be horizontal lifts and let $A^*,B^*$ be the fundamental fields associated with fixed $A,B\in\fk$. The Bismut connection of the induced structure on $P$ satisfies
    \begin{equation}
        \begin{aligned}\label{eq:app:lifting:connection}
            \overline\nabla^B_{X^h}Y^h&=(\nabla^B_XY)^h,
            &\quad \overline\nabla^B_{X^h}A^*&=0,\\
            \overline\nabla^B_{A^*}X^h&=(\mathcal F_AX)^h,
            &\quad \overline\nabla^B_{A^*}B^*&=0.
        \end{aligned}
    \end{equation}
    In particular, every fundamental vertical field is $\overline\nabla^B$-parallel. For $V_j=(-e_j)^*$, one has
    \begin{equation}\label{eq:vertical:derivative:horizontal}
        \overline\nabla^B_{V_j}X^h
        =-2\alpha\bigl(k_j\widehat\Phi_1X+t_j\widehat\Phi_2X\bigr)^h,
    \end{equation}
    where $\widehat\Phi_i(X_1+X_2)=\Phi_iX_i$ for $X_i\in\fX(S_i)$. Furthermore, since
    \begin{equation}\label{eq:app:lifting:dual}
        \overline g(\cdot,V_j)=\alpha\theta_j(\cdot),
    \end{equation}
    each component of the connection 1-form is parallel, that is,
    \begin{equation}\label{eq:app:lifting:theta:parallel}
        \overline\nabla^B\theta_j=0,
        \qquad j=1,\ldots,m.
    \end{equation}
\end{lemma}

\begin{proof}
    For arbitrary vector fields $X,Y,Z$ on $P$, the Koszul formula for the metric connection $\overline\nabla^B$ with torsion 3-form $\overline H_B$ reads
    \begin{align*}
        2 \overline g(\overline \nabla^B_XY, Z)
        &= X\pts{\overline g(Y,Z)} + Y\pts{\overline g(Z,X)}
           - Z\pts{\overline g(X,Y)} \nonumber \\
        &\quad + \overline g(Z, [X,Y])- \overline g(Y, [X,Z]) - \overline g(X, [Y,Z])\\
        &\quad +\overline H_B(X,Y,Z).\nonumber
    \end{align*}
    The horizontal and vertical distributions are orthogonal by construction. Horizontal lifts are $K$-invariant, so they commute with fundamental fields. Since $K$ is abelian, fundamental fields also commute with one another. Thus
    \begin{equation*}
        \overline g(A^*, X^h)=0
        \qandq
        [A^*,X^h]=[A^*,B^*]=0
        \quad\text{for constant }A,B\in\fk.
    \end{equation*}
    Pairing $\overline\nabla^B_{X^h}Y^h$ with a horizontal lift recovers the Koszul formula for $\nabla^B$ on the base,  since horizontal metric derivatives and horizontal brackets project to the corresponding base terms and $\overline H_B(X^h,Y^h,Z^h)=H_{a,b}(X,Y,Z)$. Its vertical component vanishes. Indeed, for each constant $A\in\fk$, we obtain from \eqref{eq:horizontal:bracket}
    \begin{align*}
        2\overline g(\overline\nabla^B_{X^h}Y^h,A^*)
        &=\overline g(A^*,-(F_\theta(X,Y))^*)
          +\overline H_B(X^h,Y^h,A^*)\\
        &=-g_K(A,F_\theta(X,Y))+g_K(F_\theta(X,Y),A)=0.
    \end{align*}
    This proves the first identity in \eqref{eq:app:lifting:connection}.
    
    We next compute $\overline\nabla^B_{X^h}A^*$. Pairing with $B^*$ and using the commutation relations above, the constancy of $\overline g(A^*,B^*)=g_K(A,B)$ and the fact that $\overline H_B(X^h,A^*,B^*)=0$, we obtain
    \begin{align*}
        2 \overline g(\overline \nabla^B_{X^h}A^*, B^*)
        &= X^h\pts{\overline g(A^*,B^*)} + A^*\pts{\overline g(B^*,X^h)} \\
        &\quad - \overline g(A^*, [X^h,B^*]) - \overline g(X^h, [A^*,B^*])\\
        &\quad +\overline H_B(X^h,A^*,B^*)\\
        &=0.
    \end{align*}
    Pairing with $Y^h$ gives
    \begin{align*}
        2 \overline g(\overline \nabla^B_{X^h}A^*, Y^h)
        &= X^h\pts{\overline g(A^*,Y^h)} + A^*\pts{\overline g(Y^h,X^h)} \\
        &\quad - \overline g(A^*, [X^h,Y^h]) - \overline g(X^h, [A^*,Y^h])\\
        &\quad +\overline H_B(X^h,A^*,Y^h)\\
       &= -\overline g(A^*, [X,Y]^h - \pts{F_\theta(X,Y)}^*) - \overline H_B(X^h, Y^h, A^*)\\
       &= \overline g(A^*, \pts{F_\theta(X,Y)}^*) - g_K(F_\theta(X,Y), A)\\
       &= g_K(A, F_\theta(X,Y)) - g_K(F_\theta(X,Y), A)\\
       &= 0,
    \end{align*}
    where we used \eqref{eq:horizontal:bracket}. Thus, $\overline \nabla^B_{X^h}A^* = 0$.
    
    Now, we compute
    \begin{align*}
        2 \overline g(\overline \nabla^B_{A^*}B^*, W)
        &= A^*\pts{\overline g(B^*,W)} + B^*\pts{\overline g(W,A^*)} - W\pts{\overline g(A^*,B^*)} \\
        &\quad + \overline g(W, [A^*,B^*])- \overline g(B^*, [A^*,W]) - \overline g(A^*, [B^*,W])\\
        &\quad +\overline H_B(A^*,B^*,W)\\
        &= A^*\pts{\overline g(B^*,W)} + B^*\pts{\overline g(W,A^*)} - W\pts{\overline g(A^*,B^*)} \\
        &\quad + \overline g(W, [A^*,B^*])- \overline g(B^*, [A^*,W]) - \overline g(A^*, [B^*,W])\\
        &\quad +0.
    \end{align*}
    If $W= C^*$, then
    \begin{align*}
        2 \overline g(\overline \nabla^B_{A^*}B^*, C^*)
        &= A^*\pts{\overline g(B^*,C^*)} + B^*\pts{\overline g(C^*,A^*)} - C^*\pts{\overline g(A^*,B^*)} \\
        &\quad + \overline g(C^*, [A^*,B^*])- \overline g(B^*, [A^*,C^*]) - \overline g(A^*, [B^*,C^*])\\
        &=0,
    \end{align*}
    where we use that $K$ is abelian and $\overline g$ evaluated on the fundamental vertical vector fields is constant. Now, if $W=X^h$, then
    \begin{align*}
        2 \overline g(\overline \nabla^B_{A^*}B^*, X^h)
        &= A^*\pts{\overline g(B^*,X^h)} + B^*\pts{\overline g(X^h,A^*)} - X^h\pts{\overline g(A^*,B^*)} \\
        &\quad + \overline g(X^h, [A^*,B^*])- \overline g(B^*, [A^*,X^h]) - \overline g(A^*, [B^*,X^h])\\
        &=0.
    \end{align*}
    Therefore, we conclude that $\overline \nabla^B_{A^*}B^* = 0$.
    
    Finally, since $\overline\nabla^B_{X^h}A^*=0$ and $[A^*,X^h]=0$, the torsion identity gives, for any $W\in\fX(P)$,
    \begin{equation*}
        \overline g(\overline\nabla^B_{A^*}X^h,W)
        =\overline H_B(A^*,X^h,W).
    \end{equation*}
    For $W=B^*$ the right-hand side vanishes because two arguments are vertical. Hence $\overline\nabla^B_{A^*}X^h$ is horizontal. For $W=Y^h$, we obtain
    \begin{equation*}
        \overline H_B(A^*,X^h,Y^h)=\overline H_B(X^h,Y^h,A^*)
        =g_K(F_\theta(X,Y),A)=g_{a,b}(\mathcal F_A X,Y).
    \end{equation*}
    Thus $\overline\nabla^B_{A^*}X^h=(\cF_AX)^h$, which proves the remaining identity in \eqref{eq:app:lifting:connection}.

    To prove \eqref{eq:vertical:derivative:horizontal}, set $A=-e_j$ in \eqref{eq:def:FA}. Since $g_K=-\alpha\pdi{\cdot,\cdot}_0$ and $F_j=2(k_j\omega_1+t_j\omega_2)$, we obtain
    \[
        g_{a,b}(\mathcal F_{-e_j}X,Y)
        =\alpha F_j(X,Y)
        =-2\alpha g_{a,b}\bigl((k_j\widehat\Phi_1+t_j\widehat\Phi_2)X,Y\bigr).
    \]
    Here we used $\omega_i(X,Y)=g_i(X_i,\Phi_iY_i)=-g_{a,b}(\widehat\Phi_iX,Y)$, since $\eta_i\circ\Phi_i=0$. This gives the stated expression. In particular, each $V_j$ is parallel by \eqref{eq:app:lifting:connection}. The metric duality relation \eqref{eq:app:lifting:dual} follows from $V_j=(-e_j)^*$ and $g_K=-\alpha\langle\cdot,\cdot\rangle_0$. Since $\overline\nabla^B$ is metric and $V_j$ is parallel, \eqref{eq:app:lifting:theta:parallel} follows.
\end{proof}

\paragraph{Parallelism of the pulled-back forms.}
It remains to show that the pullbacks of $\eta_i$ and $\omega_i$ are parallel. These forms, together with the parallel 1-forms $\theta_j$, determine the torsion in \eqref{eq:app:lifting:H}.

\begin{proposition}\label{prop:omegas:parallel}
    In the setting above,
    \begin{equation}\label{eq:prop:omegas:parallel}
        \overline\nabla^B\pi^*\eta_1
        =\overline\nabla^B\pi^*\eta_2
        =0,
        \qquad
        \overline\nabla^B\pi^*\omega_1
        =\overline\nabla^B\pi^*\omega_2
        =0.
    \end{equation}
    In particular, for the curvature components we have
    \begin{equation}\label{eq:prop:curv:comp:parallel}
        \overline\nabla^B\pi^*F_j=0,
        \qquad j=1,\ldots,m.
    \end{equation}
\end{proposition}
\begin{proof}
    Recall that $\omega_i(X,Y)=g_i(X_i,\Phi_iY_i)=g_{a,b}(X,\widehat\Phi_iY)$. For $V_j=(-e_j)^*$, the definition of $\mathcal F_A$ in \eqref{eq:def:FA} and $F_j=2(k_j\omega_1+t_j\omega_2)$ give
    \begin{equation*}
        \mathcal F_{-e_j}
        =-2\alpha(k_j\widehat\Phi_1+t_j\widehat\Phi_2),
        \qquad \widehat\Phi_i(X_1+X_2)=\Phi_iX_i
        \qwhereq
        X_i\in\fX(S_i).
    \end{equation*}
    For the contact 1-forms, $\nabla^B\eta_i=0$ by \cite[Proposition~6.1]{Andrada2024}, so \eqref{eq:app:lifting:connection} gives $(\overline\nabla^B_{X^h}\pi^*\eta_i)(Y^h)=(\nabla^B_X\eta_i)(Y)=0$. In a vertical direction, for a constant $A\in\fk$ and horizontal lift $X^h$,
    \begin{equation*}
        (\overline\nabla^B_{A^*}\pi^*\eta_i)(X^h)
        =A^*\pts{\eta_i(X)}-\eta_i(\mathcal F_AX).
    \end{equation*}
    By linearity in $A$, it suffices to take $A=-e_j$ for $j=1,\ldots,m$. For $A^*=V_j=(-e_j)^*$, we have $V_j\pts{\eta_i(X)}=0$ because $\eta_i(X)$ is a function pulled back from $M$, and vertical vectors are tangent to the fibres of $\pi$. For the second term, the formula for $\mathcal F_{-e_j}$ gives
    \begin{equation*}
        \eta_i(\mathcal F_{-e_j}X)
        =-2\alpha\sum_{\ell=1}^2 c_{j\ell}\,
        \eta_i(\widehat\Phi_\ell X)=0,
        \qquad c_{j1}=k_j,\quad c_{j2}=t_j.
    \end{equation*}
    Indeed, $\widehat\Phi_\ell X=\Phi_\ell X_\ell$ lies in the contact distribution of $S_\ell$; if $\ell=i$, $\eta_i$ annihilates it, while if $\ell\ne i$, it is tangent to the other factor and is again annihilated by $\eta_i$. By linearity in $A$, the same holds for every constant vertical fundamental field. Thus,
    \begin{equation*}
        (\overline\nabla^B_{A^*}\pi^*\eta_i)(X^h)
        =A^*\pts{\eta_i(X)}-\eta_i(\mathcal F_AX)=0.
    \end{equation*}
    Components with a vertical argument vanish as well: $\pi^*\eta_i$ annihilates vertical vectors, and $\overline\nabla^B$ preserves the horizontal/vertical splitting by \eqref{eq:app:lifting:connection}. Hence $\overline\nabla^B\pi^*\eta_i=0$.  For the fundamental 2-forms,  Lemmas~\ref{lemma:bismut:parallel:omegas} and~\ref{lemma:lifting:bismut:connection} give
    \begin{align*}
        \pts{\overline\nabla^B_{X^h}\pi^*\omega_i}(Y^h,Z^h)
        =(\nabla^B_X\omega_i)(Y,Z)
        =0.
    \end{align*}
    Moreover, for any $U,W\in\fX(P)$, we have
    \begin{align*}
        \pts{\overline\nabla^B_U\pi^*\omega_i}(V_j,W)
        = U\pts{\pi^*\omega_i(V_j,W)} - \pi^*\omega_i(\overline\nabla^B_UV_j,W) - \pi^*\omega_i(V_j,\overline\nabla^B_UW)
        =0,
    \end{align*}
    since $\pi^*\omega_i(V_j,\cdot)=0$ and $\overline\nabla^B V_j=0$. It remains to differentiate in the direction of $V_j$ with both arguments horizontal. Since $\omega_i(X,Y)$ is pulled back from $M$, its derivative along $V_j$ vanishes. By \eqref{eq:app:lifting:connection},
    \begin{equation*}
        (\overline\nabla^B_{V_j}\pi^*\omega_i)(X^h,Y^h)
        =-\omega_i(\mathcal F_{-e_j}X,Y)-\omega_i(X,\mathcal F_{-e_j}Y).
    \end{equation*}
    The endomorphism $\mathcal F_{-e_j}$ preserves both factors and restricts to $-2\alpha c_{ji}\Phi_i$ on $TS_i$, with $c_{j1}=k_j$ and $c_{j2}=t_j$. Hence the mixed terms vanish, and only the $TS_i$ components of $X$ and $Y$ contribute. Since $\Phi_i$ is skew-adjoint with respect to $g_i$,
    \begin{align*}
        (\overline\nabla^B_{V_j}\pi^*\omega_i)(X^h,Y^h)
        &=2\alpha c_{ji}\bigl(g_i(\Phi_i X_i,\Phi_i Y_i)
          +g_i(X_i,\Phi_i^2 Y_i)\bigr)=0.
    \end{align*}
    This proves \eqref{eq:prop:omegas:parallel}. Since $F_j=2(k_j\omega_1+t_j\omega_2)$ with constant coefficients, \eqref{eq:prop:curv:comp:parallel} follows.
\end{proof}

\begin{corollary}\label{cor:parallel:torsion:tot:space}
    Let $m$ be even. For every connection in the Ansatz \eqref{eq:family:connections}, the induced Bismut torsion on $P$ is parallel:
    \begin{equation*}
        \overline\nabla^B\overline H_B=0.
    \end{equation*}
    If the base data solve the CHE system, then $d\overline H_B=0$ and $\overline\rho_B=0$ as well. In this case, the induced structure is Bismut--Hermitian--Einstein for $\alpha<0$ and satisfies the corresponding pseudo-Hermitian equations in signature $(2n,m)$ for $\alpha>0$.
\end{corollary}
\begin{proof}
    Equation~\eqref{eq:prop:curv:comp:parallel} gives the parallelism of every pulled-back curvature component. Together with \eqref{eq:app:lifting:theta:parallel} and \eqref{eq:app:lifting:CS}, this implies $\overline\nabla^B CS(\theta)=0$. By \eqref{eq:torsion:prod:sasakian}, $H_{a,b}$ is a linear combination of the forms $\omega_i\wedge\eta_j$ with constant coefficients. So by \eqref{eq:prop:omegas:parallel} $\overline\nabla^B\pi^*H_{a,b}=0$ as well. We conclude that
    \begin{equation*}
        \overline\nabla^B\overline H_B
        =\overline\nabla^B\bigl(\pi^*H_{a,b}-CS(\theta)\bigr)=0.
    \end{equation*}
    This proves parallelism without using the CHE equations. For a CHE solution, \eqref{eq:total:space:bismut:closedness} gives $d\overline H_B=0$ by the Bianchi identity, and \eqref{eq:total:space:bismut:ricci} gives $\overline\rho_B=\pi^*(\rho_B+\pdi{z,F_\theta}_\fk)=0$. The signature follows from $g_K=-\alpha\pdi{\cdot,\cdot}_0$ and the orthogonal splitting $TP=HP\oplus VP$.
\end{proof}

For compact Sasakian factors, $m$ even and $\alpha<0$, the BHE structures obtained in Corollary~\ref{cor:parallel:torsion:tot:space} fall within the scope of the classification of pluriclosed manifolds with parallel Bismut torsion by Barbaro, Pediconi and Tardini \cite{Barbaro2026}. In particular, by \cite[Theorem~B]{Barbaro2026}, a finite cover of $P$ splits as a Hermitian product of a Ricci-flat Kähler manifold and a local Samelson space. In our construction, the parallelism of the Bismut torsion follows directly from the geometry of the Ansatz, independently of compactness, the closedness of the torsion and the sign of $\alpha$.

\subsection{Explicit examples}\label{subsec:Explicit:examples}

We apply Theorem~\ref{theorem:classification:solutions} to construct solutions of the coupled Hermitian--Einstein system \eqref{eq:coupled:Hermitian-einstein:syst} with non-flat connections on compact products of Sasakian manifolds. We choose the factors from the positive, null and negative $\eta$-Einstein examples in \S\ref{subsec:almost:contact}. The examples below cover all four cases of Theorem~\ref{theorem:classification:solutions}.
\bigskip

We take $m=2$ throughout. This is the smallest dimension in which every positive semidefinite $2\times2$ matrix can be realised as the Gram matrix of $k$ and $t$. Since $m$ is even, Theorem~\ref{thm:main:torsion} gives parallel Bismut torsion on each total space. The induced metric is positive definite for $\alpha<0$ and has signature $(2n,2)$ for $\alpha>0$. Let $\{e_1,e_2\}$ be the standard orthonormal basis of $(\fk,\pdi{\cdot,\cdot}_0)$. As in \S\ref{sec:the:ansatz:considered}, let $\mu_j$ denote the pullback to $P$ of the Maurer--Cartan form of the $j$-th circle factor of $K=T^2$. Write
\[
    k=(k_1,k_2),\qquad t=(t_1,t_2)\in\R^2.
\]
Thus, the connection, its curvature and the central element are given by
\begin{align*}
    \theta
    &=\sum_{i=1}^2
    \left(\mu_i+k_i\eta_1+t_i\eta_2\right)\tensor e_i,\quad
    F_\theta
    &=2\sum_{i=1}^2
    (k_i\omega_1+t_i\omega_2)\tensor e_i,\qandq
    z&=2(n_1k+n_2t).
\end{align*}

\begin{example}[Positive three-dimensional factors]
    Let $S_1=S_2=\Ss^3$, with their standard Sasaki--Einstein structures. Then
    \[
        n_1=n_2=1,\qquad
        \lambda_1=\lambda_2=2.
    \]
    Take
    \begin{equation*}
        a=0,\qquad b=\frac12,\qquad
        \alpha=-1,\qquad
        k=(0,0),\qquad
        t=\left(0,\frac{\sqrt3}{2}\right).
    \end{equation*}
    The corresponding Gram data are
    \begin{equation*}
        \norm{k}_0^2=0,\qquad
        \pdi{k,t}_0=0,\qquad
        \norm{t}_0^2=\frac34.
    \end{equation*}
    These are precisely the values prescribed by the first case of Theorem~\ref{theorem:classification:solutions}. Indeed,
    \begin{equation*}
        \frac{2-\lambda_1}{4\alpha}=0,\qquad
        \frac{a}{\alpha}=0,\qquad
        \frac{4(a^2+b^2)-\lambda_2-2}{4\alpha}
        =\frac34.
    \end{equation*}
    Moreover, the heterotic Bianchi identity is automatically satisfied: since both factors are three-dimensional, $\omega_1^2=\omega_2^2=0$, and its mixed coefficient vanishes because in this case $\alpha\pdi{k,t}_0=a=0$.

    The resulting connection and curvature are
    \begin{equation*}
        \theta
        =\mu_1\tensor e_1
        +\left(\mu_2+\frac{\sqrt3}{2}\eta_2\right)\tensor e_2,
        \qquad
        F_\theta=\sqrt3\,\omega_2\tensor e_2.
    \end{equation*}
    In particular, $F_\theta\neq0$. The central element is
    \begin{equation*}
        z=2(k+t)=(0,\sqrt3).
    \end{equation*}
    Thus Theorem~\ref{theorem:classification:solutions} gives a CHE solution on $\Ss^3\times\Ss^3$ with $F_\theta\neq0$ and $z\neq0$.

    Here $\alpha=-1<0$, so the fibre metric $g_K=-\alpha\pdi{\cdot,\cdot}_0$ is positive definite. The induced Bismut--Hermitian--Einstein structure on $P=\Ss^3\times\Ss^3\times T^2$ has parallel torsion. With $\theta_2=\mu_2+\tfrac{\sqrt3}{2}\pi^*\eta_2$, substituting $a=0$, $b=\tfrac12$ and $F_2=\sqrt3\,\omega_2$ into \eqref{eq:torsion:prod:sasakian} and \eqref{eq:app:lifting:H} gives
    \[
        \overline H_B
        =\pi^*\!\left(2\omega_1\wedge\eta_1+\tfrac12\omega_2\wedge\eta_2\right)
         +\sqrt3\,\pi^*\omega_2\wedge\theta_2.
    \]
    The plus sign of the curvature term comes from the coefficient $-\alpha$ in \eqref{eq:app:lifting:H}.
\end{example}

\begin{example}[A null Heisenberg factor and a positive sphere]\label{ex:CHE:Heisenberg}
    Let $r\geq2$, and let $S_1= H_{2r+1}/\Gamma$ be a compact quotient of the $(2r+1)$-dimensional Heisenberg group by a cocompact lattice. By the examples recalled in \S\ref{subsec:almost:contact}, it admits a null $\eta$-Einstein Sasakian structure, with
    \[
        n_1=r,\qquad \lambda_1=-2.
    \]
    Let $S_2=\Ss^3$ with its standard Sasaki--Einstein structure, so that $n_2=1$ and $\lambda_2=2$.

    Choose
    \begin{equation*}
        a=-r,\qquad b=1,\qquad
        \alpha=1,\qquad
        k=(1,0),\qquad t=(-r,0).
    \end{equation*}
    We then have
    \begin{equation*}
        \norm{k}_0^2=1,\qquad
        \pdi{k,t}_0=-r=a,\qquad
        \norm{t}_0^2=r^2=a^2+b^2-1.
    \end{equation*}
    These are exactly the Gram conditions in the third case of Theorem~\ref{theorem:classification:solutions}, corresponding to $n_1\geq2$ and $n_2=1$.

    The connection and curvature take the form
    \begin{equation*}
        \theta
        =(\mu_1+\eta_1-r\eta_2)\tensor e_1
        +\mu_2\tensor e_2,
        \qquad
        F_\theta
        =2(\omega_1-r\omega_2)\tensor e_1.
    \end{equation*}
    In particular, the connection is non-flat. Furthermore,
    \begin{equation*}
        z=2(rk+t)=0.
    \end{equation*}
    Thus, this example gives a CHE solution with vanishing central element, and hence a CYT structure on the base.

    The Bianchi identity reduces to
    \[
        -\omega_2^2=0,
    \]
    which holds because $S_2$ is three-dimensional. The induced structure on $(H_{2r+1}/\Gamma)\times\Ss^3\times T^2$ has Bismut-parallel torsion. Since $\alpha>0$, its total-space metric is indefinite.
\end{example}

\begin{example}[A negative homogeneous factor and a positive sphere]\label{ex:CHE:negative}
    Let
    \[
        S_1=\widetilde{\SL}(2,\R)/\Gamma
        \qandq S_2=\Ss^3,
    \]
    where $\Gamma$ is a uniform lattice. We equip $S_1$ with the $\eta$-Einstein Sasakian structure induced by the left-invariant structure on $\widetilde{\SL}(2,\R)$ with $\lambda_1=-4$, and $S_2$ with its standard Sasaki--Einstein structure, for which $\lambda_2=2$; see \cite[Example~6.23]{Andrada2024}. Both factors are three-dimensional.

    Take
    \begin{equation*}
        a=-\frac32,\qquad b=\frac12,\qquad
        \alpha=1,\qquad
        k=\left(\sqrt{\frac32},0\right),\qquad
        t=\left(-\sqrt{\frac32},0\right).
    \end{equation*}
    The Gram data are
    \begin{equation*}
        \norm{k}_0^2=\norm{t}_0^2=\frac32,
        \qquad
        \pdi{k,t}_0=-\frac32=a.
    \end{equation*}
    On the other hand, the first case of Theorem~\ref{theorem:classification:solutions} prescribes
    \begin{equation*}
        \frac{2-\lambda_1}{4\alpha}=\frac32,
        \qquad
        \frac{a}{\alpha}=-\frac32,
        \qquad
        \frac{4(a^2+b^2)-\lambda_2-2}{4\alpha}
        =\frac32.
    \end{equation*}
    Hence the prescribed Gram matrix is realised by these vectors.

    The connection and curvature are
    \begin{equation*}
        \theta
        =\left(\mu_1+\sqrt{\frac32}(\eta_1-\eta_2)\right)
            \tensor e_1
        +\mu_2\tensor e_2,
        \qquad
        F_\theta
        =\sqrt6(\omega_1-\omega_2)\tensor e_1.
    \end{equation*}
    In particular, $F_\theta\neq0$, while
    \begin{equation*}
        z=2(k+t)=0.
    \end{equation*}
    Since both factors are three-dimensional, the Bianchi identity reduces to the mixed condition $\alpha\pdi{k,t}_0=a$, which is satisfied.

    We thus obtain another CHE solution with a non-flat connection and vanishing central element, this time on a compact product with a negative $\eta$-Einstein factor.
\end{example}

\begin{example}[Null Brieskorn--Pham links of different dimensions]\label{ex:CHE:quasiregular}
    Let
    \[
        S_1=K(3,3,3),
        \qquad
        S_2=K(4,4,4,4)
    \]
    be the links of the polynomials
    \[
        f_3(z_0,z_1,z_2)=z_0^3+z_1^3+z_2^3,
        \qquad
        f_4(z_0,z_1,z_2,z_3)
        =z_0^4+z_1^4+z_2^4+z_3^4.
    \]
    Both polynomials have an isolated singularity at the origin. In each case all weights are equal to one and their sum equals the degree. By Theorem~\ref{thm:eta-einstein:links}, the induced Sasakian structures can be deformed to null $\eta$-Einstein structures. We equip the links with these deformed structures. Since the links have dimensions three and five, respectively, we have
    \[
        n_1=1,\qquad n_2=2,\qquad
        \lambda_1=\lambda_2=-2.
    \]

    Choose
    \begin{equation*}
        a=0,\qquad b=\frac{\sqrt3}{2},\qquad
        \alpha=1,\qquad
        k=(1,0),\qquad
        t=\left(0,\frac{\sqrt3}{2}\right).
    \end{equation*}
    The Gram conditions are
    \begin{equation*}
        \norm{k}_0^2=1,\qquad
        \pdi{k,t}_0=0,\qquad
        \norm{t}_0^2=\frac34=a^2+b^2.
    \end{equation*}
    These agree with the second case of Theorem~\ref{theorem:classification:solutions}, since $n_1=1$, $n_2\geq2$ and $\lambda_2=-2$.

    The corresponding connection and curvature are
    \begin{equation*}
        \theta
        =(\mu_1+\eta_1)\tensor e_1
        +\left(\mu_2+\frac{\sqrt3}{2}\eta_2\right)
            \tensor e_2,
        \qquad
        F_\theta
        =2\omega_1\tensor e_1
        +\sqrt3\,\omega_2\tensor e_2.
    \end{equation*}
    The central element is nonzero:
    \begin{equation*}
        z=2(n_1k+n_2t)=(2,2\sqrt3).
    \end{equation*}
    The Bianchi identity is satisfied because all three coefficients in \eqref{eq:system:for:het:bianchi:prod:sasaki} vanish for these parameters. Hence we obtain a CHE solution with a non-flat connection on the compact manifold $K(3,3,3)\times K(4,4,4,4)$. Its induced total-space metric is indefinite, and its Bismut torsion is parallel.

    Alternatively, we may replace $S_2$ with the Brieskorn--Pham link $K(3,3,6,6)$, of weighted degree $d=6$ and weights $\bw=(2,2,1,1)$. The induced Sasakian structure is quasi-regular \cite[Proposition~9.2.4]{Boyer2008} but not regular, since the weights are not pairwise coprime \cite[Proposition~3.8]{Boyer2023}. Since $|\bw|=d$, we may deform it to a null $\eta$-Einstein structure while preserving the Reeb field \cite[Theorems~17 and~26]{Boyer2006}. The deformed structure is therefore still quasi-regular but not regular, and all the preceding computations remain unchanged.
\end{example}

\begin{example}[Products of higher-dimensional null links]
    The previous example extends to products of higher-dimensional Brieskorn--Pham links. For every integer $p\geq4$, consider the Fermat polynomial
    \begin{equation*}
        f_p(z_0,\ldots,z_{p-1})
        =z_0^p+\cdots+z_{p-1}^p
    \end{equation*}
    and its link
    \[
        K_{f_p}
        =\{f_p=0\}\cap\Ss^{2p-1}.
    \]
    This link has dimension $2p-3=2(p-2)+1$. Since its weights are all equal to one and its weighted degree is $p$, Theorem~\ref{thm:eta-einstein:links} gives a null $\eta$-Einstein Sasakian structure after a suitable deformation. Thus, writing $n_p=p-2$, we have $\lambda_p=-2$.

    Let $p,q\geq4$ and take
    \[
        S_1=K_{f_p},\qquad S_2=K_{f_q},
        \qquad n_1=p-2,\quad n_2=q-2.
    \]
    Both factors have dimension at least five and are null $\eta$-Einstein. We choose
    \begin{equation*}
        a=0,\qquad b=1,\qquad
        \alpha=1,\qquad
        k=(1,0),\qquad t=(0,1).
    \end{equation*}
    The Gram data satisfy
    \begin{equation*}
        \norm{k}_0^2=1,\qquad
        \pdi{k,t}_0=0,\qquad
        \norm{t}_0^2=1.
    \end{equation*}
    These are precisely the conditions in the fourth case of Theorem~\ref{theorem:classification:solutions}.

    The resulting connection and curvature are
    \begin{equation*}
        \theta
        =(\mu_1+\eta_1)\tensor e_1
        +(\mu_2+\eta_2)\tensor e_2,
        \qquad
        F_\theta
        =2\omega_1\tensor e_1
        +2\omega_2\tensor e_2.
    \end{equation*}
    The central element is
    \begin{equation*}
        z=2(n_1k+n_2t)
        =\bigl(2(p-2),2(q-2)\bigr),
    \end{equation*}
    and the curvature is nonzero. Thus every product $K_{f_p}\times K_{f_q}$ in this family carries a CHE solution with a non-flat connection.

    For instance, when $p=4$ and $q=5$, the base $K_{f_4}\times K_{f_5}$ has real dimension twelve and complex dimension six. With the connection above, the central element is $z=(4,6)$. The induced metric on the total space has signature $(12,2)$, and the Bismut torsion is parallel.
\end{example}

The two products of three-dimensional factors illustrate Case~1 of Theorem~\ref{theorem:classification:solutions}. The links of dimensions three and five illustrate Case~2, the Heisenberg quotient paired with $\Ss^3$ illustrates Case~3, and the higher-dimensional links illustrate Case~4. All these connections are non-flat. The central element vanishes precisely in Examples~\ref{ex:CHE:Heisenberg} and~\ref{ex:CHE:negative}, where the bases carry the CYT structures described in \cite[Example~6.23]{Andrada2024}.

These constructions also illustrate the restriction in Theorem~\ref{theorem:main}. Since factors of dimension at least five must be null $\eta$-Einstein, the positive $\eta$-Einstein structures on spheres and 3-Sasakian manifolds discussed in \S\ref{subsec:almost:contact} are excluded in these dimensions. Positive factors are nevertheless allowed in dimension three, as in the examples above.

\appendix

\section{Comparison of sign conventions for the coupled Hermitian--Einstein system}\label{sec:sign:conventions}

We compare our conventions for the fundamental 2-form and the Bismut--Ricci form with those used by García-Fernández and González Molina in \cite[eqs.~4.7 and~5.2]{Garcia-Fernandez2025}. Throughout the comparison, we fix the Hermitian manifold $(M^{2n},g,J)$, the connection $\theta$ and the pairing $\pdi{\cdot,\cdot}_{\fk}$. In particular, $F_\theta$ is of type $(1,1)$ in both conventions.

Our forms $\omega_-=\omega$ and $\rho_B^-=\rho_B$ in \eqref{eq:coupled:Hermitian-einstein:syst} agree with those of Andrada and Tolcachier \cite[eqs.~5.2 and~6.4]{Andrada2024}. We use $\omega_+$ and $\rho_B^+$ for the corresponding forms in \cite{Garcia-Fernandez2025}. In a $g$-orthonormal frame $\{e_j\}_{j=1}^{2n}$, we have
\begin{align*}
    \omega_-(X,Y)&=g(X,JY),
    &\rho_B^-(V,W)&=\frac12\sum_{j=1}^{2n} g\pts{R_{\nabla^B}(V,W)e_j,Je_j},\\
    \omega_+(X,Y)&=g(JX,Y),
    &\rho_B^+(V,W)&=\frac12\sum_{j=1}^{2n} g\pts{R_{\nabla^B}(V,W)Je_j,e_j}.
\end{align*}
Since $J$ and $R_{\nabla^B}(V,W)$ are both skew-adjoint with respect to $g$, it follows that
\[
    \omega_-=-\omega_+ \qandq \rho_B^-=-\rho_B^+.
\]

As $J$ is fixed, so is $d^c$. The Bismut connection and its torsion 3-form $H_B$ are the same in both conventions. In particular,
\[
    H_B=d^c\omega_-=-d^c\omega_+,
    \qquad dH_B=dd^c\omega_-=-dd^c\omega_+.
\]
To compare the central elements, suppose that the Hermitian--Yang--Mills equation holds for $\omega_+$ with central element $z_+$. Then
\[
    F_\theta\wedge\omega_-^{n-1}
    =(-1)^{n-1}\frac{z_+}{n}\tensor\omega_+^n
    =-\frac{z_+}{n}\tensor\omega_-^n.
\]
Thus $z_-=-z_+$. Since $\rho_B^-=-\rho_B^+$ as well, the left-hand side of the central Bismut--Ricci equation changes by an overall factor of $-1$.

We obtain the following equivalent systems, with our convention on the left:
\begin{align*}
    F_\theta\wedge\omega_-^{n-1}
    &=\frac{z_-}{n}\tensor\omega_-^n,
    &F_\theta\wedge\omega_+^{n-1}
    &=\frac{z_+}{n}\tensor\omega_+^n,\\
    \rho_B^-+\pdi{z_-,F_\theta}_{\fk}&=0,
    &\rho_B^++\pdi{z_+,F_\theta}_{\fk}&=0,\\
    dd^c\omega_- -\pdi{F_\theta\wedge F_\theta}_{\fk}&=0,
    &dd^c\omega_++\pdi{F_\theta\wedge F_\theta}_{\fk}&=0.
\end{align*}
The curvature term $\pdi{F_\theta\wedge F_\theta}_{\fk}$ is unchanged, whereas $dd^c\omega_-=-dd^c\omega_+$. Thus the third equation in each column expresses the same heterotic Bianchi identity
\[
    dH_B=\pdi{F_\theta\wedge F_\theta}_{\fk}.
\]

\section{Related torus-bundle constructions}\label{sec:torus:bundle:appendix}

We compare our Ansatz with two constructions of González Molina \cite[\S~6.3.2]{GonzalezMolina2024}, which build on the Hermitian geometry of torus bundles studied in \cite{Goldstein2004,Grantcharov2008}. Each of the two CHE constructions involves two principal bundles. The total space of a torus bundle $p:X\to Z$ carries the Hermitian structure, and the CHE system couples this structure to a connection on a gauge bundle $P\to X$. We compare the Hermitian manifolds, the gauge bundles and the connections in turn.

As in Appendix~\ref{sec:sign:conventions}, our fundamental form $\omega(V,W)=g(V,JW)$ is the negative of the one used by González Molina. This also applies to the Kähler forms on the base. We identify $\fu(1)=i\R$ with $\R$ by $iu\mapsto u$. An $i\R$-valued connection form $A$ and its curvature $F_A$ are therefore represented by $-iA$ and $-iF_A$, respectively.

\subsection{González Molina's constructions}

Let $(Z,g_Z,J_Z,\omega_Z)$ be a compact Kähler manifold of complex dimension $N\geq1$. For $j=1,\ldots,2r$, let $L_j\to Z$ be a holomorphic line bundle with a Hermitian--Einstein metric $h_j$. Write $q_j:P_j=\U(L_j,h_j)\to Z$ for its unitary frame bundle and $A_j$ for its Chern connection. With $\theta_j=-iA_j$ and $F_j=-iF_{A_j}$, we have
\begin{equation*}
    d\theta_j=q_j^*F_j,
    \qquad F_j\wedge\omega_Z^{N-1}=\frac{\gamma_j}{N}\,\omega_Z^N,
    \qquad \gamma_j\in\R.
\end{equation*}
The fibre product
\begin{equation*}
    T^{2r}\longrightarrow X\defeq P_1\times_Z\cdots\times_Z P_{2r}
    \xrightarrow{p} Z
\end{equation*}
is a principal torus bundle. We denote the pullbacks of the $\theta_j$ to $X$ by the same symbols. Together they define a connection $\boldsymbol{\theta} = (\theta_1,\cdots, \theta_{2r})$ on $X$. We omit pullbacks from the base when the maps are clear.

Let $J_F$ be an invariant complex structure on the torus. The total space carries the complex structure
\begin{equation*}
    J_X=\boldsymbol\theta^{\perp}J_Zp_*+J_F\circ\boldsymbol\theta,
\end{equation*}
where $J_Z$ is the complex structure of $Z$ and $\boldsymbol\theta^{\perp}:p^*TZ\to\ker\boldsymbol\theta$ denotes the horizontal lift. In the vertical term, we identify $u\in\R^{2r}$ with its fundamental field $u^*$, as in \S\ref{subsec:bismut:parallel}. Since the $F_j$ are of type $(1,1)$, the argument in \cite[Lemma~7.1.6]{GonzalezMolina2024} shows that $J_X$ is integrable. Thus $X$ has complex dimension $N+r$. For $\tau>0$, the Hermitian structure of \cite[eq.~6.3.12]{GonzalezMolina2024} takes the form
\begin{equation*}
    \omega_X=p^*\omega_Z+\frac{\tau}{2}\sum_{j=1}^{2r}(J_X\theta_j)\wedge\theta_j,
    \qquad g_X=-\omega_X(\cdot,J_X\cdot).
\end{equation*}
Here $J_X\theta_j=-\theta_j\circ J_X$, and we write $\tau$ for the parameter denoted by $b$ in that formula. On vertical vectors we obtain
\begin{equation*}
    g_X(u^*,u^*)=\frac{\tau}{2}\bigl(\norm{u}_0^2+\norm{J_Fu}_0^2\bigr).
\end{equation*}
The sign of the vertical term in $\omega_X$ differs from that in Remark~\ref{rmk:lifted:fundamental:form}, where the metric on the gauge group is $g_K=-\pdi{\cdot,\cdot}_{\fk}$.

\paragraph{The Calabi--Eckmann construction.}
Take $r=1$ and $Z=Z_1\times Z_2$, with $n_i=\dim_{\C}Z_i$ and $N=n_1+n_2$. Each positive-dimensional factor is a compact Kähler--Einstein manifold with positive scalar curvature. We normalise its Kähler form $\omega_{Z_i}$ so that $\rho_{Z_i}=\omega_{Z_i}$. One factor may be a point, in which case we omit its contribution. With $\pr_i:Z\to Z_i$ the projections, set
\begin{equation*}
    \omega_Z=a_1\omega_{Z_1}+a_2\omega_{Z_2},
    \qquad a_1,a_2>0,
    \qquad L_i=\pr_i^*K_{Z_i}^{-k_i},
    \qquad k_i\in\mathbb Z.
\end{equation*}
With the induced metrics, the real Chern curvatures are $F_i=k_i\omega_{Z_i}$. Here the integers $k_i$ denote exponents. We use $k$ without indices for the vector in \eqref{eq:family:connections}. In the basis of fundamental fields of the two circles, the fibre complex structure associated with $\beta=x+iy\in\C\setminus\R$ has matrix
\begin{equation}\label{eq:raul:elliptic:complex:structure}
    J_F=\frac{1}{y}
    \begin{pmatrix}
        -x&-(x^2+y^2)\\
        1&x
    \end{pmatrix}.
\end{equation}

For the gauge bundle, González Molina takes the unitary frame bundle $P=\U(\mathcal E,h)\to X$ of
\begin{equation}\label{eq:raul:CE:gauge:bundle}
    \mathcal E=p^*\bigl(\pr_1^*K_{Z_1}^{-\ell_1}\tensor\pr_2^*K_{Z_2}^{-\ell_2}\bigr),
    \qquad \ell_1,\ell_2\in\mathbb Z,
\end{equation}
with the induced metric $h$. The real Chern curvature and the central element are
\begin{equation*}
    F_{\mathcal E}=\ell_1\omega_{Z_1}+\ell_2\omega_{Z_2},
    \qquad z=n_1\frac{\ell_1}{a_1}+n_2\frac{\ell_2}{a_2}.
\end{equation*}
If $z_{\mathrm R}\in i\R$ denotes the central element in \cite[eq.~6.3.30]{GonzalezMolina2024}, then $z=i z_{\mathrm R}$ by Appendix~\ref{sec:sign:conventions}. The pairing in \cite[eq.~6.3.29]{GonzalezMolina2024} becomes $\pdi{u,v}_\alpha=-\alpha(iu)(iv)=\alpha uv$ for $u,v\in\R$. We restrict to $\alpha\neq0$ as in \eqref{eq:pairing:ansatz}.

By \cite[Proposition~6.3.8]{GonzalezMolina2024}, solutions in this family occur only for $Z=\{\ast\}\times\mathbb{CP}^1$ or $Z=\mathbb{CP}^1\times\mathbb{CP}^1$, up to interchanging the factors and subject to the parameter conditions in that proposition. The corresponding total spaces $X$ have complex dimensions two and three, respectively.

\paragraph{Torus bundles over Calabi--Yau manifolds.}
Let $Z$ be a compact Kähler Calabi--Yau manifold with a Ricci-flat Kähler metric. For the Hermitian--Einstein line bundles $L_j$ of the general construction, take the standard fibre complex structure
\begin{equation*}
    J_F e_{2j-1}=e_{2j},
    \qquad J_F e_{2j}=-e_{2j-1},
    \qquad j=1,\ldots,r,
\end{equation*}
where $e_1,\ldots,e_{2r}$ form the standard basis of $\R^{2r}$. The unitary reduction of the pullback of the bundle in \cite[eq.~6.3.43]{GonzalezMolina2024} is
\begin{equation*}
    P=p^*X=X\times_Z X\longrightarrow X,
    \qquad (x,x')\longmapsto x.
\end{equation*}
The diagonal section $x\mapsto(x,x)$ gives the trivialisation $(x,u)\mapsto(x,x\cdot u)$ of $P$. In this trivialisation the connection pulled back from the second factor is
\begin{equation*}
    \theta=\mu+\sum_{j=1}^{2r}\theta_j\tensor e_j,
\end{equation*}
where $\mu$ denotes the Maurer--Cartan form of $T^{2r}$. With $\pdi{\cdot,\cdot}_\alpha=\alpha\pdi{\cdot,\cdot}_0$ and vertical scale $\tau=\alpha>0$, these data solve the CHE system by \cite[Proposition~6.3.11]{GonzalezMolina2024}.

\subsection{Comparison with our Ansatz}

Let $S_1$ and $S_2$ be compact regular Sasakian manifolds, viewed as principal $\Ss^1$-bundles $\pi_i:S_i\to Z_i$ over their Kähler quotients, with connection 1-forms $\eta_i$. Denote the Kähler forms on the quotients by $\omega_i^T$ \cite[Theorem~3]{Boyer2006}. In our conventions,
\begin{equation*}
    \pi_i^*\omega_i^T=\omega_i,
    \qquad d\eta_i=2\pi_i^*\omega_i^T.
\end{equation*}

\paragraph{The underlying Hermitian manifold.}
Let $\mathcal L_i\to Z_i$ be the Hermitian line bundle with unitary frame bundle $S_i$. Since $2\omega_i^T$ is of type $(1,1)$, the connection $\eta_i$ defines a holomorphic structure on $\mathcal L_i$ for which it is the Chern connection. Set
\begin{equation*}
    Z=Z_1\times Z_2,\qquad
    L_i=\pr_i^*\mathcal L_i,\qquad
    \omega_Z=\pr_1^*\omega_1^T+\pr_2^*\omega_2^T.
\end{equation*}
The curvatures $F_i=2\pr_i^*\omega_i^T$ satisfy the Hermitian--Einstein equation with $\gamma_i=2n_i$. The unitary frame bundles of $L_1$ and $L_2$ are $S_1\times Z_2$ and $Z_1\times S_2$, respectively. Thus
\begin{equation*}
    X=(S_1\times Z_2)\times_Z(Z_1\times S_2)\cong S_1\times S_2=M
\end{equation*}
as principal $T^2$-bundles. Under this identification, $\theta_i=\eta_i$ and the horizontal Hermitian structures agree.

Setting $\beta=a+ib$ in \eqref{eq:raul:elliptic:complex:structure} gives the matrix of $J_{a,b}$ on the fibres in the basis $(\xi_1,\xi_2)$. Hence
\begin{equation*}
    \omega_X=\omega_1+\omega_2
    -\frac{\tau(1+a^2+b^2)}{2b}\,\eta_1\wedge\eta_2.
\end{equation*}
Comparing with \eqref{eq:fundamental:form:prod:sasakian}, we see that $\omega_X=\omega_{a,b}$ if and only if
\begin{equation}\label{eq:raul:vertical:scale:matching}
    \tau=\frac{2b^2}{1+a^2+b^2}.
\end{equation}
Thus the Hermitian structure on $S_1\times S_2$ arises from the torus-bundle construction without any $\eta$-Einstein assumption.

The two CHE constructions impose further conditions. If $S_i$ is $\eta$-Einstein with constant $\lambda_i$, its quotient is Kähler--Einstein with Einstein constant $\lambda_i+2$ \cite[Theorem~19]{Boyer2006}. In the positive case, set $\omega_{Z_i}=(\lambda_i+2)\omega_i^T$, so that $\rho_{Z_i}=\omega_{Z_i}$. In the Calabi--Eckmann construction, matching the horizontal metrics and the Chern curvatures amounts to requiring $a_i\omega_{Z_i}=\omega_i^T$ and $k_i\omega_{Z_i}=2\omega_i^T$. Equivalently,
\begin{equation*}
    k_i=\frac{2}{\lambda_i+2}\in\mathbb Z_{>0},
    \qquad a_i=\frac{1}{\lambda_i+2}=\frac{k_i}{2}.
\end{equation*}
To compare the connections, we further assume a unitary isomorphism $\mathcal L_i\cong K_{Z_i}^{-k_i}$ identifying their Chern connections.

If both factors are null $\eta$-Einstein, the quotient metric on $Z$ is Ricci-flat. The standard fibre complex structure in the Calabi--Yau construction corresponds to $\beta=i$, hence to $a=0$ and $b=1$. Equation~\eqref{eq:raul:vertical:scale:matching} then gives $\tau=1$.

\paragraph{The principal bundle.}
Our gauge bundle is $P=M\times T^m$. In the Calabi--Eckmann construction, the gauge bundle over $X\cong M$ is the unitary frame bundle of $\mathcal E$ in \eqref{eq:raul:CE:gauge:bundle}. It is smoothly trivial if
\begin{equation}\label{eq:raul:CE:triviality:condition}
    \ell_i=c_i k_i,\qquad c_i\in\mathbb Z,\qquad i=1,2.
\end{equation}
Indeed, each point of $X$ specifies a unitary frame of each $L_i$, giving a tautological section of $p^*L_i$. The tensor product of the $c_i$-th powers of these sections trivialises $\mathcal E$, with negative powers interpreted using the dual frames. In the Calabi--Yau construction the diagonal section trivialises $p^*X$ for every choice of the $L_j$.

\paragraph{The principal connection.}
Let $\mu=\theta_0$ denote the pullback of the Maurer--Cartan form of the fibre torus. Our connection \eqref{eq:family:connections} is then
\begin{equation}\label{eq:our:gauge:connection:comparison}
    \theta=\mu+k\tensor\eta_1+t\tensor\eta_2,
    \qquad k,t\in\R^m.
\end{equation}
In the Calabi--Eckmann case, the tensor product connection in the tautological frame determined by \eqref{eq:raul:CE:triviality:condition} gives
\begin{equation*}
    \theta=\mu+c_1\eta_1+c_2\eta_2.
\end{equation*}
This is the rank-one case of \eqref{eq:our:gauge:connection:comparison}, with $k=c_1$ and $t=c_2$. It lies within the Ansatz of \S\ref{sec:the:ansatz:considered}, although Theorem~\ref{theorem:classification:solutions} assumes $m\geq2$.

For the Calabi--Yau construction with $r=1$ and $X\cong M$ as above, the diagonal section gives
\begin{equation*}
    \theta=\mu+e_1\tensor\eta_1+e_2\tensor\eta_2.
\end{equation*}
Thus $m=2$, $k=e_1$ and $t=e_2$. Since the Calabi--Yau construction requires $\tau=\alpha$ and \eqref{eq:raul:vertical:scale:matching} gives $\tau=1$ for $a=0$ and $b=1$, the vertical metrics agree precisely when $\alpha=1$.

\bigskip

The two constructions overlap in the regular Sasakian setting. González Molina's construction allows Kähler bases that need not be products of Sasakian quotients. Our Ansatz does not require the Sasakian structures to be regular, as illustrated by Example~\ref{ex:CHE:quasiregular}. The gauge bundle is trivial, and the vectors $k$ and $t$ in \eqref{eq:our:gauge:connection:comparison} are arbitrary before we impose the CHE equations. Under the bundle identifications described above, the connections in González Molina's two families correspond to the specific choices of $k$ and $t$ given in each case.

\clearpage
\phantomsection
\addcontentsline{toc}{section}{References}

\bibliographystyle{chealpha}
\bibliography{Bernardo/Ber_bib_2025}

\end{document}

%% file: Bernardo/Ber_configs.tex
\usepackage{blindtext}
\usepackage{listings}
\usepackage{xcolor}

\definecolor{codegreen}{rgb}{0,0.6,0}
\definecolor{codegray}{rgb}{0.5,0.5,0.5}
\definecolor{codepurple}{rgb}{0.58,0,0.82}
\definecolor{backcolour}{rgb}{0.95,0.95,0.92}

\lstdefinestyle{mystyle}{
    backgroundcolor=\color{backcolour},   
    commentstyle=\color{codegreen},
    keywordstyle=\color{magenta},
    numberstyle=\tiny\color{codegray},
    stringstyle=\color{codepurple},
    basicstyle=\ttfamily\footnotesize,
    breakatwhitespace=false,         
    breaklines=true,                 
    captionpos=b,                    
    keepspaces=true,                 
    numbers=left,                    
    numbersep=5pt,                  
    showspaces=false,                
    showstringspaces=false,
    showtabs=false,                  
    tabsize=2
}

\usepackage{times} 

\usepackage[utf8]{inputenc}
\usepackage{amssymb, amsmath, amsfonts}
\usepackage{graphicx}
\usepackage{amsthm}
\usepackage{babel}
\usepackage{stmaryrd}
\SetSymbolFont{stmry}{bold}{U}{stmry}{m}{n}
\usepackage{import}   
\usepackage{xifthen}
\usepackage{pdfpages} 
\usepackage{transparent}
\usepackage{calc}
\usepackage[shortlabels]{enumitem}
\usepackage{mathtools}
\usepackage{slashed} 
\usepackage{accents}
\usepackage{multicol}
\usepackage{bbm}
\usepackage{colonequals}
\usepackage{yhmath}

\usepackage{tikz}
\usepackage[all]{xy} 
\usetikzlibrary{cd}

\usepackage{array}
\usepackage{booktabs}
\usepackage{longtable}

\usepackage{microtype} 
\providecommand\phantomsection{}

\usepackage{wrapfig} 
\usepackage{float} 
\usepackage{caption}
\usepackage{subcaption}
\usepackage{pgfplots}
\pgfplotsset{compat=1.15}
\usepackage{mathrsfs}
\usetikzlibrary{arrows}

\usepackage{verbatim}
\usepackage{framed}
\usepackage{cancel}
\usepackage{xfrac}
\usepackage{rotating}
\usepackage{enumitem}
\usepackage{xcolor}
\usepackage{mathrsfs}
\usepackage{textgreek}
\usepackage{todonotes}
\usepackage{soul}

\usepackage{titlesec}
\usepackage{appendix}

\usepackage[pageanchor, backref=page, colorlinks=true, linkcolor = blue]{hyperref}
\hypersetup{colorlinks=true,citecolor=blue, urlcolor = red}
\renewcommand*{\backref}[1]{}
\renewcommand*{\backrefalt}[4]
{%
    \ifcase #1 (Not cited.)%
        \or        ($\Rsh$~#2.)
        \else      ($\Rsh$~#2.)
    \fi
}

\usepackage[capitalise]{cleveref}

%% file: Bernardo/Ber_comandos.tex

\newcommand{\ra}{{\rm a}}
\newcommand{\rb}{{\rm b}}
\newcommand{\rc}{{\rm c}}
\newcommand{\rd}{{\rm d}}
\newcommand{\re}{{\rm e}}
\newcommand{\rf}{{\rm f}}
\newcommand{\rg}{{\rm g}}
\newcommand{\rh}{{\rm h}}
\newcommand{\ri}{{\rm i}}
\newcommand{\rj}{{\rm j}}
\newcommand{\rmk}{{\rm k}}
\newcommand{\rl}{{\rm l}}
\newcommand{\rmm}{{\rm m}}
\newcommand{\rn}{{\rm n}}
\newcommand{\ro}{{\rm o}}
\newcommand{\rp}{{\rm p}}
\newcommand{\rmq}{{\rm q}}
\newcommand{\rr}{{\rm r}}
\newcommand{\rs}{{\rm s}}
\newcommand{\rt}{{\rm t}}
\newcommand{\ru}{{\rm u}}
\newcommand{\rv}{{\rm v}}
\newcommand{\rw}{{\rm w}}
\newcommand{\rx}{{\rm x}}
\newcommand{\ry}{{\rm y}}
\newcommand{\rz}{{\rm z}}
\newcommand{\rA}{{\rm A}}
\newcommand{\rB}{{\rm B}}
\newcommand{\rC}{{\rm C}}
\newcommand{\rD}{{\rm D}}
\newcommand{\rE}{{\rm E}}
\newcommand{\rF}{{\rm F}}
\newcommand{\rG}{{\rm G}}
\newcommand{\rH}{{\rm H}}
\newcommand{\rI}{{\rm I}}
\newcommand{\rJ}{{\rm J}}
\newcommand{\rK}{{\rm K}}
\newcommand{\rL}{{\rm L}}
\newcommand{\rM}{{\rm M}}
\newcommand{\rN}{{\rm N}}
\newcommand{\rO}{{\rm O}}
\newcommand{\rP}{{\rm P}}
\newcommand{\rQ}{{\rm Q}}
\newcommand{\rR}{{\rm R}}
\newcommand{\rS}{{\rm S}}
\newcommand{\rT}{{\rm T}}
\newcommand{\rU}{{\rm U}}
\newcommand{\rV}{{\rm V}}
\newcommand{\rW}{{\rm W}}
\newcommand{\rX}{{\rm X}}
\newcommand{\rY}{{\rm Y}}
\newcommand{\rZ}{{\rm Z}}

\newcommand{\sfa}{{\sf a}}
\newcommand{\sfb}{{\sf b}}
\newcommand{\sfc}{{\sf c}}
\newcommand{\sfd}{{\sf d}}
\newcommand{\sfe}{{\sf e}}
\newcommand{\sff}{{\sf f}}
\newcommand{\sfg}{{\sf g}}
\newcommand{\sfh}{{\sf h}}
\newcommand{\sfi}{{\sf i}}
\newcommand{\sfj}{{\sf j}}
\newcommand{\sfk}{{\sf k}}
\newcommand{\sfl}{{\sf l}}
\newcommand{\sfm}{{\sf m}}
\newcommand{\sfn}{{\sf n}}
\newcommand{\sfo}{{\sf o}}
\newcommand{\sfp}{{\sf p}}
\newcommand{\sfq}{{\sf q}}
\newcommand{\sfr}{{\sf r}}
\newcommand{\sfs}{{\sf s}}
\newcommand{\sft}{{\sf t}}
\newcommand{\sfu}{{\sf u}}
\newcommand{\sfv}{{\sf v}}
\newcommand{\sfw}{{\sf w}}
\newcommand{\sfx}{{\sf x}}
\newcommand{\sfy}{{\sf y}}
\newcommand{\sfz}{{\sf z}}
\newcommand{\sfA}{{\sf A}}
\newcommand{\sfB}{{\sf B}}
\newcommand{\sfC}{{\sf C}}
\newcommand{\sfD}{{\sf D}}
\newcommand{\sfE}{{\sf E}}
\newcommand{\sfF}{{\sf F}}
\newcommand{\sfG}{{\sf G}}
\newcommand{\sfH}{{\sf H}}
\newcommand{\sfI}{{\sf I}}
\newcommand{\sfJ}{{\sf J}}
\newcommand{\sfK}{{\sf K}}
\newcommand{\sfL}{{\sf L}}
\newcommand{\sfM}{{\sf M}}
\newcommand{\sfN}{{\sf N}}
\newcommand{\sfO}{{\sf O}}
\newcommand{\sfP}{{\sf P}}
\newcommand{\sfQ}{{\sf Q}}
\newcommand{\sfR}{{\sf R}}
\newcommand{\sfS}{{\sf S}}
\newcommand{\sfT}{{\sf T}}
\newcommand{\sfU}{{\sf U}}
\newcommand{\sfV}{{\sf V}}
\newcommand{\sfW}{{\sf W}}
\newcommand{\sfX}{{\sf X}}
\newcommand{\sfY}{{\sf Y}}
\newcommand{\sfZ}{{\sf Z}}

\newcommand{\ua}{{\underline a}}
\newcommand{\ub}{{\underline b}}
\newcommand{\uc}{{\underline c}}
\newcommand{\ud}{{\underline d}}
\newcommand{\ue}{{\underline e}}
\newcommand{\uf}{{\underline f}}
\newcommand{\ug}{{\underline g}}
\newcommand{\uh}{{\underline h}}
\newcommand{\ui}{{\underline i}}
\newcommand{\uj}{{\underline j}}
\newcommand{\uk}{{\underline k}}
\newcommand{\um}{{\underline m}}
\newcommand{\un}{{\underline n}}
\newcommand{\uo}{{\underline o}}
\newcommand{\up}{{\underline p}}
\newcommand{\uq}{{\underline q}}
\newcommand{\ur}{{\underline r}}
\newcommand{\us}{{\underline s}}
\newcommand{\ut}{{\underline t}}
\newcommand{\uu}{{\underline u}}
\newcommand{\uv}{{\underline v}}
\newcommand{\uw}{{\underline w}}
\newcommand{\ux}{{\underline x}}
\newcommand{\uy}{{\underline y}}
\newcommand{\uz}{{\underline z}}
\newcommand{\uA}{{\underline A}}
\newcommand{\uB}{{\underline B}}
\newcommand{\uC}{{\underline C}}
\newcommand{\uD}{{\underline D}}
\newcommand{\uE}{{\underline E}}
\newcommand{\uF}{{\underline F}}
\newcommand{\uG}{{\underline G}}
\newcommand{\uH}{{\underline H}}
\newcommand{\uI}{{\underline I}}
\newcommand{\uJ}{{\underline J}}
\newcommand{\uK}{{\underline K}}
\newcommand{\uL}{{\underline L}}
\newcommand{\uM}{{\underline M}}
\newcommand{\uN}{{\underline N}}
\newcommand{\uO}{{\underline O}}
\newcommand{\uP}{{\underline P}}
\newcommand{\uQ}{{\underline Q}}
\newcommand{\uR}{{\underline R}}
\newcommand{\uS}{{\underline S}}
\newcommand{\uT}{{\underline T}}
\newcommand{\uU}{{\underline U}}
\newcommand{\uV}{{\underline V}}
\newcommand{\uW}{{\underline W}}
\newcommand{\uX}{{\underline X}}
\newcommand{\uY}{{\underline Y}}
\newcommand{\uZ}{{\underline Z}}

\newcommand{\ba}{{\bf a}}
\newcommand{\bb}{{\bf b}}
\newcommand{\bc}{{\bf c}}
\newcommand{\bd}{{\bf d}}
\newcommand{\be}{{\bf e}}
\newcommand{\bff}{{\bf f}}
\newcommand{\bg}{{\bf g}}
\newcommand{\bh}{{\bf h}}
\newcommand{\bi}{{\bf i}}
\newcommand{\bj}{{\bf j}}
\newcommand{\bk}{{\bf k}}
\newcommand{\bl}{{\bf l}}
\newcommand{\bm}{{\bf m}}
\newcommand{\bn}{{\bf n}}
\newcommand{\bo}{{\bf o}}
\newcommand{\bp}{{\bf p}}
\newcommand{\bq}{{\bf q}}
\newcommand{\br}{{\bf r}}
\newcommand{\bs}{{\bf s}}
\newcommand{\bt}{{\bf t}}
\newcommand{\bu}{{\bf u}}
\newcommand{\bv}{{\bf v}}
\newcommand{\bw}{{\bf w}}
\newcommand{\bx}{{\bf x}}
\newcommand{\by}{{\bf y}}
\newcommand{\bz}{{\bf z}}
\newcommand{\bA}{{\bf A}}
\newcommand{\bB}{{\bf B}}
\newcommand{\bC}{{\bf C}}
\newcommand{\bD}{{\bf D}}
\newcommand{\bE}{{\bf E}}
\newcommand{\bF}{{\bf F}}
\newcommand{\bG}{{\bf G}}
\newcommand{\bH}{{\bf H}}
\newcommand{\bI}{{\bf I}}
\newcommand{\bJ}{{\bf J}}
\newcommand{\bK}{{\bf K}}
\newcommand{\bL}{{\bf L}}
\newcommand{\bM}{{\bf M}}
\newcommand{\bN}{{\bf N}}
\newcommand{\bO}{{\bf O}}
\newcommand{\bP}{{\bf P}}
\newcommand{\bQ}{{\bf Q}}
\newcommand{\bR}{{\bf R}}
\newcommand{\bS}{{\bf S}}
\newcommand{\bT}{{\bf T}}
\newcommand{\bU}{{\bf U}}
\newcommand{\bV}{{\bf V}}
\newcommand{\bW}{{\bf W}}
\newcommand{\bX}{{\bf X}}
\newcommand{\bY}{{\bf Y}}
\newcommand{\bZ}{{\bf Z}}

\newcommand{\cA}{\mathcal{A}}
\newcommand{\cB}{\mathcal{B}}
\newcommand{\cC}{\mathcal{C}}
\newcommand{\cD}{\mathcal{D}}
\newcommand{\cE}{\mathcal{E}}
\newcommand{\cF}{\mathcal{F}}
\newcommand{\cG}{\mathcal{G}}
\newcommand{\cH}{\mathcal{H}}
\newcommand{\cI}{\mathcal{I}}
\newcommand{\cJ}{\mathcal{J}}
\newcommand{\cK}{\mathcal{K}}
\newcommand{\cL}{\mathcal{L}}
\newcommand{\cM}{\mathcal{M}}
\newcommand{\cN}{\mathcal{N}}
\newcommand{\cO}{\mathcal{O}}
\newcommand{\cP}{\mathcal{P}}
\newcommand{\cQ}{\mathcal{Q}}
\newcommand{\cR}{\mathcal{R}}
\newcommand{\cS}{\mathcal{S}}
\newcommand{\cT}{\mathcal{T}}
\newcommand{\cU}{\mathcal{U}}
\newcommand{\cV}{\mathcal{V}}
\newcommand{\cW}{\mathcal{W}}
\newcommand{\cX}{\mathcal{X}}
\newcommand{\cY}{\mathcal{Y}}
\newcommand{\cZ}{\mathcal{Z}}

\newcommand{\sA}{\mathscr{A}}
\newcommand{\sB}{\mathscr{B}}
\newcommand{\sC}{\mathscr{C}}
\newcommand{\sD}{\mathscr{D}}
\newcommand{\sE}{\mathscr{E}}
\newcommand{\sF}{\mathscr{F}}
\newcommand{\sG}{\mathscr{G}}
\newcommand{\sH}{\mathscr{H}}
\newcommand{\sI}{\mathscr{I}}
\newcommand{\sJ}{\mathscr{J}}
\newcommand{\sK}{\mathscr{K}}
\newcommand{\sL}{\mathscr{L}}
\newcommand{\sM}{\mathscr{M}}
\newcommand{\sN}{\mathscr{N}}
\newcommand{\sO}{\mathscr{O}}
\newcommand{\sP}{\mathscr{P}}
\newcommand{\sQ}{\mathscr{Q}}
\newcommand{\sR}{\mathscr{R}}
\newcommand{\sS}{\mathscr{S}}
\newcommand{\sT}{\mathscr{T}}
\newcommand{\sU}{\mathscr{U}}
\newcommand{\sV}{\mathscr{V}}
\newcommand{\sW}{\mathscr{W}}
\newcommand{\sX}{\mathscr{X}}
\newcommand{\sY}{\mathscr{Y}}
\newcommand{\sZ}{\mathscr{Z}}

\newcommand{\fa}{{\mathfrak a}}
\newcommand{\fb}{{\mathfrak b}}
\newcommand{\fc}{{\mathfrak c}}
\newcommand{\fd}{{\mathfrak d}}
\newcommand{\fe}{{\mathfrak e}}
\newcommand{\ff}{{\mathfrak f}}
\newcommand{\fg}{{\mathfrak g}}
\newcommand{\frg}{{\mathfrak g}}
\newcommand{\fh}{{\mathfrak h}}
\newcommand{\fri}{{\mathfrak i}}
\newcommand{\fj}{{\mathfrak j}}
\newcommand{\fk}{{\mathfrak k}}
\newcommand{\fl}{{\mathfrak l}}
\newcommand{\fm}{{\mathfrak m}}
\newcommand{\fn}{{\mathfrak n}}
\newcommand{\fo}{{\mathfrak o}}
\newcommand{\fp}{{\mathfrak p}}
\newcommand{\fq}{{\mathfrak q}}
\newcommand{\fr}{{\mathfrak r}}
\newcommand{\fs}{{\mathfrak s}}
\newcommand{\ft}{{\mathfrak t}}
\newcommand{\fu}{{\mathfrak u}}
\newcommand{\fv}{{\mathfrak v}}
\newcommand{\fw}{{\mathfrak w}}
\newcommand{\fx}{{\mathfrak x}}
\newcommand{\fy}{{\mathfrak y}}
\newcommand{\fz}{{\mathfrak z}}
\newcommand{\fA}{{\mathfrak A}}
\newcommand{\fB}{{\mathfrak B}}
\newcommand{\fC}{{\mathfrak C}}
\newcommand{\fD}{{\mathfrak D}}
\newcommand{\fE}{{\mathfrak E}}
\newcommand{\fF}{{\mathfrak F}}
\newcommand{\fG}{{\mathfrak G}}
\newcommand{\fH}{{\mathfrak H}}
\newcommand{\fI}{{\mathfrak I}}
\newcommand{\rII}{{\rm II}}
\newcommand{\rIII}{{\rm III}}
\newcommand{\rIV}{{\rm IV}}
\newcommand{\fJ}{{\mathfrak J}}
\newcommand{\fK}{{\mathfrak K}}
\newcommand{\fL}{{\mathfrak L}}
\newcommand{\fM}{{\mathfrak M}}
\newcommand{\fN}{{\mathfrak N}}
\newcommand{\fO}{{\mathfrak O}}
\newcommand{\fP}{{\mathfrak P}}
\newcommand{\fQ}{{\mathfrak Q}}
\newcommand{\fR}{{\mathfrak R}}
\newcommand{\fS}{{\mathfrak S}}
\newcommand{\fT}{{\mathfrak T}}
\newcommand{\fU}{{\mathfrak U}}
\newcommand{\fV}{{\mathfrak V}}
\newcommand{\fW}{{\mathfrak W}}
\newcommand{\fX}{{\mathfrak X}}
\newcommand{\fY}{{\mathfrak Y}}
\newcommand{\fZ}{{\mathfrak Z}}

\newcommand{\slD}{\slashed D}
\newcommand{\slS}{\slashed S}

\newcommand{\corte}{\slashed}
\newcommand{\Sc}{\corte{S}}
\newcommand{\Scc}{\Sc_{\C}}
\newcommand{\Scp}{\Sc^{+}}
\newcommand{\Scn}{\Sc^{-}}
\newcommand{\Dc}{\corte{D}}
\newcommand{\Dca}{\Dc_{A}}


\newcommand{\K}{\mathbb{K}}
\newcommand{\N}{\bN}
\newcommand{\Z}{\bZ}
\newcommand{\Q}{\bQ}
\newcommand{\R}{\mathbb{R}}
\newcommand{\C}{\mathbb{C}}
\renewcommand{\H}{\bH}
\newcommand{\Oc}{\bO}


\newcommand{\su}{\mathfrak{su}}
\renewcommand{\so}{\mathfrak{so}}
\newcommand{\spin}{\mathfrak{spin}}
\newcommand{\spinc}{\mathfrak{spin}^{c}}
\newcommand{\gl}{\mathfrak{gl}}
\newcommand{\fsl}{\mathfrak{sl}}
\newcommand{\fpu}{\mathfrak{pu}}

\renewcommand{\O}{{\rm O}}
\newcommand{\SO}{{\rm SO}}
\newcommand{\Sp}{{\rm Sp}}
\newcommand{\Spin}{{\rm Spin}}
\newcommand{\Spinc}{\mathrm{Spin}^{c}}
\newcommand{\pin}{\mathrm{Pin}}
\newcommand{\SU}{{\rm SU}}
\newcommand{\GL}{\mathrm{GL}}
\newcommand{\Aff}{\mathrm{Aff}}
\newcommand{\SL}{\mathrm{SL}}
\newcommand{\U}{{\rm U}}
\newcommand{\PU}{{\bP\U}}
\newcommand{\PGL}{\bP\GL}


\newcommand{\Amp}{{\rm Amp}}
\newcommand{\Pic}{{\rm Pic}}
\renewcommand{\P}{\bP}
\newcommand{\Irr}{{\rm Irr}}
\newcommand{\Coh}{{\rm Coh}}
\newcommand{\alg}{\rm alg}
\renewcommand{\top}{\rm top}
\newcommand{\Ad}{\mathrm{Ad}}
\newcommand{\Aut}{\mathrm{Aut}}
\newcommand{\Crit}{\mathrm{Crit}}
\renewcommand{\det}{\mathop\mathrm{det}\nolimits}
\newcommand{\Diff}{\mathrm{Diff}}
\newcommand{\End}{{\mathrm{End}}}
\newcommand{\cEnd}{\cE nd}
\newcommand{\sEnd}{\sE nd}
\renewcommand{\epsilon}{\varepsilon}
\newcommand{\eps}{\epsilon}
\newcommand{\Hilb}{\mathrm{Hilb}}
\newcommand{\Hol}{\mathrm{Hol}}
\newcommand{\Hom}{{\mathrm{Hom}}}
\newcommand{\Isom}{\mathrm{Isom}}
\newcommand{\Iso}{{\mathrm{Iso}}}
\newcommand{\Lie}{\mathrm{Lie}}
\newcommand{\lcm}{\mathrm{lcm}}
\newcommand{\Ric}{{\rm Ric}}
\newcommand{\YM}{{\rm YM}}
\newcommand{\ad}{\mathrm{ad}}
\newcommand{\ch}{{\rm ch}}
\newcommand{\codim}{\mathop{\mathrm{codim}}}
\newcommand{\coker}{\mathop{\mathrm{coker}}}
\newcommand{\comass}{\mathop{\rm comass}}
\newcommand{\delbar}{\bar \del}
\newcommand{\del}{\partial}
\newcommand{\diag}{\mathrm{diag}}
\newcommand{\diam}{\mathrm{diam}}
\newcommand{\dvol}{\mathop\mathrm{dvol}\nolimits}
\newcommand{\id}{\mathrm{id}}
\newcommand{\im}{\mathop{\mathrm{im}}}
\renewcommand{\Im}{\mathop{\mathrm{Im}}}
\newcommand{\incl}{\hookrightarrow}
\newcommand{\ind}{\mathop{\mathrm{index}}}
\newcommand{\into}{\hookrightarrow}
\newcommand{\iso}{\cong}
\newcommand{\loc}{{\rm loc}}
\newcommand{\orb}{{\rm orb}}
\newcommand{\pr}{\mathrm{pr}}
\newcommand{\rank}{\mathop{\mathrm{rank}}}
\newcommand{\reg}{\mathop{\rm reg}}
\renewcommand{\Re}{\mathop{\mathrm{Re}}}
\newcommand{\RF}{{\rm RF}}
\newcommand{\sing}{\mathop{\rm sing}}
\newcommand{\spec}{\mathrm{spec}}
\newcommand{\supp}{\mathop{\mathrm{supp}}}
\newcommand{\tr}{\mathop{\mathrm{tr}}\nolimits}
\newcommand{\rk}{\mathop{\mathrm{rk}}\nolimits}
\newcommand{\vol}{\mathrm{vol}}
\newcommand{\wto}{\rightharpoonup}
\newcommand{\zbar}{\overline z}
\newcommand{\Rep}{\mathrm{Rep}}
\newcommand{\Sym}{\mathrm{Sym}}
\newcommand{\Ext}{\mathrm{Ext}}
\newcommand{\sign}{\mathrm{sign}}
\newcommand{\Fr}{{\rm Fr}}
\newcommand{\an}{\mathrm{an}}
\newcommand{\Bl}{\mathrm{Bl}}
\newcommand{\PD}{\mathrm{PD}}
\newcommand{\Fix}{\mathrm{Fix}}
\newcommand{\ev}{\mathrm{ev}}
\newcommand{\Stab}{\mathop{\mathrm{Stab}}}

\newcommand{\hol}{\mathrm{hol}}
\newcommand{\qand}{\quad\text{and}}
\newcommand{\andq}{\text{and}\quad}
\newcommand{\qandq}{\quad\text{and}\quad}
\newcommand{\qwithq}{\quad\text{with}\quad}
\newcommand{\qforq}{\quad\text{for}\quad}
\newcommand{\qwhereq}{\quad\text{where}\quad}

\newcommand{\co}{\mskip0.5mu\colon\thinspace}
\def\<{\mathopen{}\left<}
\def\>{\right>\mathclose{}}
\def\({\mathopen{}\left(}
\def\){\right)\mathclose{}}
\def\abs#1{\mathopen|#1\mathclose|}    
\def\wtilde{\widetilde}

\newcommand{\floor}[1]{\lfloor#1\rfloor}


\newcommand{\mfrak}{\mathfrak}
\newcommand{\mcal}{\mathcal}
\newcommand{\vet}{\mathbf}

\newcommand{\lto}{\longrightarrow}

\newcommand{\homot}{\simeq}
\newcommand{\homott}{\sim}
\newcommand{\homol}{\sim}
\newcommand{\defeq}{\coloneqq}
\newcommand{\tensor}{\otimes}
\newcommand{\hodge}{{*}}

\newcommand{\chapeu}{\widehat}
\newcommand{\fecho}{\overline}
\newcommand{\til}{\Tilde}
\newcommand{\wtil}{\widetilde}
\newcommand{\interior}{\mathring}
\newcommand{\barra}[1]{\underline #1}

\newcommand{\menos}{\setminus}
\newcommand{\cont}{\subset}
\newcommand{\bordo}{\partial}

\newcommand{\Span}{\mathrm{span}}
\newcommand{\spanR}{\Span_{\R}}
\newcommand{\spanC}{\Span_{\C}}
\newcommand{\spanK}{\Span_{\K}}
\newcommand{\spanQ}{\Span_{\Q}}
\newcommand{\Ker}{\mathop{\mathrm{Ker}}}
\newcommand{\Fred}{\mathrm{Fred}}

\newcommand{\norm}[1]{\lVert#1\rVert}
\newcommand{\iprod}{\mathbin{\lrcorner}} 
\newcommand{\pts}[1]{\left( #1 \right)} 
\newcommand{\Mod}[1]{\ (\mathrm{mod}\ #1)}
\newcommand{\pdi}[1]{\left\langle #1 \right\rangle} 
\newcommand{\bracl}[1]{ [\![ #1 ]\!]}
\newcommand{\prodint}[2]{\left\langle #1,#2\right\rangle}
\newcommand{\Reprodint}[2]{\operatorname{Re}\left\langle #1,#2\right\rangle}

\newcommand{\nablac}{\nabla^{*}\nabla}
\newcommand{\grad}{\mbox{grad}}
\newcommand{\divv}{\mbox{div}}
\newcommand{\dLie}{\mathcal{L}}

\newcommand{\vphi}{\varphi}
\newcommand{\vepsilon}{\varepsilon}
\newcommand{\vtheta}{\vartheta}

\newcommand{\PP}{\mathbb{P}}
\newcommand{\Ccl}{\mathbb{C}\ell}
\newcommand{\Cl}{\hbox{C}\ell}
\newcommand{\Ricc}{\mbox{Ricc}}
\newcommand{\ric}{\mbox{ric}}
\newcommand{\Ss}{\mathbb{S}}
\newcommand{\Rr}{\mathfrak{R}}

\newcommand{\G}{\mcal{G}}
\newcommand{\M}{\mcal{M}}
\newcommand{\Mirr}{\M_{irr}}
\newcommand{\B}{\mcal{B}}
\newcommand{\Birr}{\mcal{B}_{irr}}
\newcommand{\SW}{\textit{\textbf{SW}}}
\newcommand{\Cirr}{\mcal{C}_{irr}}
\newcommand{\Zirr}{\mcal{Z}_{irr}}
\newcommand{\rfrak}{\mfrak{r}}
\newcommand{\rfrakk}{\mfrak{r}^{*}}
\newcommand{\PSW}{\mcal{P}\SW }
\newcommand{\perturb}{W^{3,2}(i\Lambda^{2}_{+}T^{*}M)}
\newcommand{\SWM}{\textit{\textbf{sw}}_{M}}
\newcommand{\leftbrack}{[\![}
\newcommand{\rightbrack}{]\!]}
\newcommand{\starseven}{\overset{\scriptscriptstyle 7}{*}}

\newcommand{\qedball}{\hfill{$\bigcirc$}}
\newcommand{\qedtriangle}{\hfill{$\triangle$}}

\newcommand{\qeq}{\quad\text{e}\quad}

\theoremstyle{plain}
\newtheorem{theorem}{Theorem}[section]
\newtheorem{lemma}[theorem]{Lemma}
\providecommand*{\lemmaautorefname}{Lemma}
\newtheorem{proposition}[theorem]{Proposition}
\providecommand*{\propositionautorefname}{Proposition}
\newtheorem{corollary}[theorem]{Corollary}
\providecommand*{\corollaryautorefname}{Corollary}
\newtheorem{conjecture}{Problema}
\providecommand*{\conjectureautorefname}{Problem}
\newtheorem{definition}[theorem]{Definition}
\providecommand*{\definitionautorefname}{Definition}
\newtheorem{obj}{Objetivo}
\newtheorem{question}{Question}
\newtheorem{maintheorem}{Theorem}
\renewcommand{\themaintheorem}{\Alph{maintheorem}}
\setcounter{tocdepth}{2}
\setcounter{secnumdepth}{3}

\theoremstyle{definition}
\newtheorem{examplee}[theorem]{Example}
	\newenvironment{example}{
	        \begin{examplee}
	    }{
	        \qedtriangle 
	        \end{examplee}
	    }
\providecommand*{\exampleeautorefname}{Example}

\theoremstyle{remark}
\newtheorem{remarke}[theorem]{Remark}
	\newenvironment{remark}{
	        \begin{remarke}
	    }{
	        $\hfill\bigcirc $
	        \end{remarke}\vspace{.2cm}
	    }
\providecommand*{\remarkeautorefname}{Remark}
    
\numberwithin{equation}{section}

\newcommand{\delum}{\dfrac{\partial}{\partial x^1}}
\newcommand{\deldois}{\dfrac{\partial}{\partial x^2}}
\newcommand{\delj}{\dfrac{\partial}{\partial x^j}}
\newcommand{\deli}{\dfrac{\partial}{\partial x^i}}
\newcommand{\delk}{\dfrac{\partial}{\partial x^k}}
\newcommand{\deln}{\dfrac{\partial}{\partial x^n}}
\newcommand{\delyum}{\dfrac{\partial}{\partial y^1}}
\newcommand{\delydois}{\dfrac{\partial}{\partial y^2}}
\newcommand{\delyj}{\dfrac{\partial}{\partial y^j}}
\newcommand{\delyi}{\dfrac{\partial}{\partial y^i}}
\newcommand{\delyk}{\dfrac{\partial}{\partial y^k}}
\newcommand{\delyn}{\dfrac{\partial}{\partial y^n}}
\renewcommand{\indent}{\hspace{0.3cm}}
\renewcommand{\cos}{\operatorname{cos}}
\renewcommand{\sin}{\operatorname{sen}}
\newcommand{\ddt}[1]{\left.\frac{d}{dt}\left(#1\right)\right\rvert_{t=0}}
\newcommand{\dddt}[1]{\left.\frac{d^2}{dt^2}\left(#1\right)\right\rvert_{t=0}}
\newcommand{\ddto}[1]{\left.\frac{d}{dt}\left(#1\right)\right\rvert_{t=s}}
\newcommand{\pd}[3]{\left.\frac{\partial #1}{\partial #2}\right\rvert_{#3}}
\newcommand{\pdd}[2]{\frac{\partial #1}{\partial #2}}
\newcommand{\ddts}[1]{\left.\frac{d}{dt}#1\right\rvert_{t=0}}